\documentclass[hidelinks,onefignum,onetabnum]{siamart251216}
\usepackage{mathtools}
\usepackage{algorithm}
\usepackage{algorithmic}
\usepackage{subfigure}
\usepackage{enumitem}
\usepackage{adjustbox}
\usepackage{xcolor}
\usepackage{colortbl}
\usepackage{amsmath}
\usepackage[percent]{overpic}
\usepackage{bm}
\usepackage{tikz}
\usetikzlibrary{arrows.meta, positioning}
\newlist{questions}{enumerate}{1}
\newsiamthm{assumption}{ASSUMPTION}
\setlist[questions]{label=(Q-\arabic*), leftmargin=*, align=left}
\allowdisplaybreaks[4]
\usepackage{amsfonts}
\usepackage{mathtools}
\allowdisplaybreaks[4]
\newsiamremark{remark}{Remark}

\headers{A Loosely Coupled Scheme for FSI}{S. Guo and T. Richter}
\title{A Concurrent Loosely Coupled Scheme for Fluid-Structure Interaction with Unconditional Stability and Optimal Temporal and $L^2$ Convergence \thanks{Submitted to the editors DATE.
\funding{The authors gratefully acknowledge the funding by the European Regional Development Fund (ERDF) within the programme Research and Innovation -- Grant Number ZS/2023/12/182075. SG is also affiliated to the International Max Planck Research School for Systems and Process Engineering for a Sustainable Chemical Production (IMPRS SysProSus), Magdeburg, Germany.}}}
\author{Shihan Guo\thanks{Institute for Analysis and Numerics, Otto-von-Guericke-Universit\"at Magdeburg, Magdeburg, 39106, Germany (\email{shihan.guo@ovgu.de}, \email{thomas.richter@ovgu.de}).}
\and Thomas Richter\footnotemark[2]}

\ifpdf
\hypersetup{
  pdftitle={A Concurrent Loosely Coupled Scheme for Fluid-Structure Interaction with Unconditional Stability and Optimal Temporal and $L^2$ Convergence},
  pdfauthor={Shihan Guo, Thomas Richter}
}
\fi

\begin{document}
\maketitle

\begin{abstract}
Loosely coupled schemes for fluid–thick-structure interaction have been extensively studied over the past decades owing to their modular implementation and low memory requirements. However, existing schemes suffer from either suboptimal temporal convergence or stability restrictions. In this work, we propose a scheme that closes the triangle of loose coupling, unconditional stability, and optimal temporal convergence. Moreover, the interface coupling conditions are approximated using solutions from the previous time step, allowing the fluid and structure subproblems to be solved in parallel. The optimal $L^\infty(0, T;L^2)$ accuracy $\mathcal{O}(\tau + h^{k+1})$ is studied by leveraging the dynamic Ritz projection, where $\tau, h, k$ denote the temporal and spatial mesh size and the polynomial degree, respectively. Our analysis and numerical experiments also provide insights into the conditions under which existing loosely coupled schemes may recover optimal convergence.
\end{abstract}


\section{Introduction}
Fluid–structure interaction (FSI) plays an important role in applications ranging from biomedical device design to environmental modeling \cite{doi:10.1137/20M1365144, canic2024extendedonedimensionalreducedmodel, wong2020shear}. Robust numerical solvers are essential for not only deepening theoretical understanding, but also facilitating accurate and efficient large-scale simulations. In this work, we consider a classic FSI model \cite{richter2017fluid}, where the fluid domain $\Omega_f$, the thick structural domain $\Omega_s$, and the corresponding interface $\Gamma$ are all assumed to be fixed. Furthermore, the fluid dynamics is governed by the Stokes equations, while the structural response is described by the linear elasticity equations:
\begin{equation}
  \begin{aligned}
    \rho_f\frac{\partial\boldsymbol{u}}{\partial t}-\nabla\cdot\boldsymbol{\sigma}_f(\boldsymbol{u}, p)&=0,\\
    \nabla\cdot\boldsymbol{u}&=0,\qquad&&\text{in}\ \Omega_f,\\
    \rho_s\frac{\partial\boldsymbol{\xi}}{\partial t} - \nabla\cdot\boldsymbol{\sigma}_s(\boldsymbol{\eta})&=0,\\
    \frac{\partial{\boldsymbol{\eta}}}{\partial t}&=\boldsymbol{\xi},\qquad&&\text{in}\ \Omega_s,\\
    \boldsymbol{u}&=\boldsymbol{\xi},\quad\qquad&&\text{on}\ \Gamma,\\
    \boldsymbol{n}_f\cdot\boldsymbol{\sigma}_f&=\boldsymbol{n}_f\cdot\boldsymbol{\sigma}_s,\qquad&&\text{on}\ \Gamma.
  \end{aligned}
  \label{fsi_problem}
\end{equation}
\begingroup\sloppy
Here, $\boldsymbol{n}_f$ denotes the outward normal on $\partial\Omega_f$. The fluid stress tensor is given by $\boldsymbol{\sigma}_f\left(\boldsymbol{u}, p\right)=-p \boldsymbol{I}+2 \mu_f \mathbb{D}(\boldsymbol{u})$, where $\mu_f$ is the fluid viscosity, and $\mathbb{D}(\boldsymbol{u})=\left(\nabla \boldsymbol{u}+\allowbreak(\nabla \boldsymbol{u})^T\right) / 2$ is the strain rate tensor. $\boldsymbol{\sigma}_s$ represents the structure stress tensor defined by
$
\boldsymbol{\sigma}_s(\boldsymbol{\eta})=2\mu_s\mathbb D(\boldsymbol{\eta})+\lambda_s\nabla\cdot\boldsymbol{\eta}\boldsymbol{I}.
$
Let $\Sigma_f := \partial\Omega_f\setminus\Gamma$ and $\Sigma_s := \partial\Omega_s\setminus\Gamma$. For simplicity, we consider the FSI problem \eqref{fsi_problem} under the homogeneous Dirichlet boundary conditions, i.e.
\begin{equation}
    \boldsymbol{u}=0 \text{ on } \Sigma_f, \qquad \boldsymbol{\eta}=0 \text{ on } \Sigma_s.
\end{equation}
In addition, the whole system is complemented with the initial conditions
$\boldsymbol{u}(0)=\boldsymbol{u}_0, \boldsymbol{\eta}(0)=\boldsymbol{\eta}_0, \boldsymbol{\xi}(0)=\boldsymbol{\xi}_0$. The analysis can also be extended to closed or periodic interfaces, thereby covering a broad range of practical FSI configurations.

Numerical methods to FSI are generally classified into monolithic and partitioned schemes. Monolithic solvers treat all variables as a whole, solving the fluid and structure equations within a unified algebraic system \cite{richter2013fully, richter2010finite, failer2020parallel}. Without introducing splitting errors on the interface, monolithic solvers are usually unconditionally stable, and easy to achieve optimal convergence rate in both time and space. Recently, Burman, Li and Tang \cite{burman2025dynamic} presented a seminal error analysis of a monolithic scheme, establishing optimal-order convergence in $L^\infty(0,T;L^2)$ by introducing a dynamic Ritz projection. Despite these advantages, substantial memory requirements of monolithic solvers can limit their applicability to large-scale 3D simulations. To address this computational challenge, much research has been devoted to developing efficient preconditioners and iterative solvers for the resulting giant algebraic systems \cite{failer2020parallel, gee2011truly}.

Partitioned schemes, in contrast, decompose the coupled system into separate fluid and structural subproblems, allowing the reuse of existing fluid and structural solvers while reducing memory requirements. A partitioned approach may employ either a strongly coupled procedure \cite{bukavc2021refactorization, badia2008fluid}, generally requiring sub-iterations within each time step, or a loosely coupled strategy that advances the subproblems without such iterations. Loosely coupled schemes are particularly attractive due to the absence of sub-iterations and their potential for high computational efficiency. However, achieving both stability and optimal convergence remains challenging for loosely coupled schemes. In particular, the so-called added-mass effect can severely destabilize partitioned coupling when the fluid and structural densities are comparable \cite{causin2005added, idelsohn2009fluid}. Recent developments of Robin–Robin loosely coupled schemes have successfully addressed this stability issue, but their temporal convergence rates remain suboptimal. Moreover, existing error estimates for loosely coupled schemes are generally not optimal with respect to the mesh size $h$ in the $L^\infty(0,T;L^2)$ norm. A comparative overview of these schemes is provided in Table \ref{overview}.
\begin{table}[H]
    \caption{A comparative overview of different loosely coupled
    schemes and the unclosed triangle.}
    \label{overview}
    \centering
    \footnotesize
    \setlength{\tabcolsep}{2pt}
    \begin{tabular*}{\linewidth}{@{}l@{\extracolsep{\fill}}ll@{}}
    \hline
    Scheme & $L^2$ velocity error & Stability\\
    \hline
    Fern\'andez and Mullaert~\cite{fernandez2016convergence}, $r=0$
        & $\mathcal{O}(\tau+h+\sqrt{\tau/h})$ & Unconditional \\
    Fern\'andez and Mullaert~\cite{fernandez2016convergence}, $r=2^{~*}$
        & $\mathcal{O}(\tau+h+\tau^2\sqrt{\tau/h})$ & $\tau\le C h^{6/5}$ \\
    Seboldt et al.~\cite{seboldt2021noniterative}
        & $\mathcal{O}(\sqrt{\tau})$ & Unconditional \\
    Bukač~\cite{bukavc2021extension}
        & $\mathcal{O}(\tau)$ (observed) & Parameter related$^{~**}$ \\
    Burman et al.~\cite{burman2022stability, Guzman2020}
        & $\mathcal{O}(\sqrt{\tau}+h)$ & Unconditional \\
    Guo et al.~\cite{GUO2027115545}
        & $\mathcal{O}(\sqrt{\tau})$ & Unconditional \\
    Burman et al.~\cite{burman2025robin}
        & $\mathcal{O}(\tau\sqrt{1+\log(\tau^{-1})}+h)$ & Unconditional \\
    \hline
    \textbf{Present concurrent scheme} & $\bm{\mathcal{O}(\tau+h^{k+1})}$ & \textbf{Unconditional} \\
    \hline
    \end{tabular*}
    \par\smallskip
    \parbox{\linewidth}{\footnotesize
    $^{*}$ $r=0$ denotes no extrapolation and $r=2$ second-order extrapolation.\\
    $^{**}$ Condition (32) in \cite{bukavc2021extension} constrains the parameters relative to $h$, with no explicit restriction on $\tau$.}
\end{table}

Decoupled schemes with unconditional stability and optimal temporal convergence have been extensively studied in many multiphysics scenarios, such as the Stokes-Darcy system \cite{cao2014parallel} and the fluid-poroelastic structure interactions \cite{guo2024fullyparallelizablelooselycoupled}. For FSI with a thin-structure wall, an optimal-order $L^\infty(0, T; L^2)$ error was also provided \cite{li2024optimal}. Thus, a series of open questions below motivate this work. 
\begin{questions}
    \item Is it possible to close the triangle of loose coupling, unconditional stability, and optimal temporal convergence? Moreover, the scheme should preferably be parallelizable. \label{Q1}

    \item After answering \ref{Q1}, does the numerical analysis provide insights into the conditions under which existing loosely coupled schemes may recover optimal convergence rates?\label{Q2}
    
    \item Can the dynamic Ritz projection be extended to the proposed loosely coupled scheme to establish an optimal  $L^\infty(0,T;L^2)$ convergence rate $\mathcal{O}(\tau + h^{k+1}$)? \label{Q3}
\end{questions}
In this work, we will provide affirmative answers to all of the questions. In optimized Schwarz methods \cite{gander2006optimized}, Robin transmission conditions approximate the nonlocal Dirichlet-to-Neumann operator by a scalar multiple of the identity, while Ventcel transmission conditions also account for tangential variation. This observation motivates the inclusion of the Laplace--Beltrami operator in our interface conditions.

The rest of the paper is organized as follows. In Section 2, we propose the concurrent loosely coupled scheme. Stability and temporal error estimates are also provided in this section, giving an answer to \ref{Q1} and \ref{Q2}. In Section 3, we introduce the dynamic Ritz projection and study the fully discrete error estimates, answering \ref{Q3}. Numerical experiments are presented in section 4 to support the answers for \ref{Q1}-\ref{Q3}. Finally, Section 5
concludes this paper with several future research prospects.

\section{The concurrent loosely coupled scheme}
In this section, we present a concurrent loosely coupled scheme for solving the FSI problem, designed to allow fully parallel computation. 
For simplicity, we consider a uniform partition of the time interval $[0, T]$ with step size $\tau$. Let $N\tau=T$ and $t_n=n\tau$. The variables with superscript $n$ represent the approximate solutions of corresponding exact solutions at $t_n$. At each time step $t_n$, we solve the following two subproblems concurrently.\\
\textbf{Fluid subproblem:} Given $\boldsymbol{u}^{n}, p^{n}, \boldsymbol{\xi}^{n}, F^n=\boldsymbol{\sigma}^n_f\boldsymbol{n}_f, S^n=\boldsymbol{\sigma}^n_s\boldsymbol{n}_f$, find $\boldsymbol{u}^{n+1}$ and $p^{n+1}$ such that
\begin{equation}
\label{fluid_sub}
\begin{aligned}
&\rho_f\frac{\boldsymbol{u}^{n+1}-\boldsymbol{u}^n}{\tau} - \nabla\cdot\boldsymbol{\sigma}_f(\boldsymbol{u}^{n+1},p^{n+1})=0&& \text{in }\Omega_f,\\
&\nabla\cdot\boldsymbol{u}^{n+1}=0&& \text{in }\Omega_f,\\
&\boldsymbol{u}^{n+1}=0 && \text{on }\Sigma_f,\\
&{L}\boldsymbol{u}^{n+1} - \beta\Delta_\Gamma\boldsymbol{u}^{n+1}+ F^{n+1}=\frac{L}{2}(\boldsymbol{u}^n+\boldsymbol{\xi}^n)-\frac{\beta}{2}\Delta_\Gamma(\boldsymbol{u}^{n}+\boldsymbol{\xi}^n)+\frac{1}{2}( F^{n}+S^n)
&& \text{on }\Gamma.
\end{aligned}
\end{equation}
\textbf{Structure subproblem:} Given $\boldsymbol{u}^{n}, p^{n}, \boldsymbol{\eta}^n, \boldsymbol{\xi}^{n}, F^n, S^n$, find $\boldsymbol{\eta}^{n+1}$ and $\boldsymbol{\xi}^{n+1}$ such that\begin{equation}
\label{structure_sub}
\begin{aligned}
&\rho_s\frac{\boldsymbol{\xi}^{n+1}-\boldsymbol{\xi}^n}{\tau} - \nabla\cdot\boldsymbol{\sigma}_s(\boldsymbol{\eta}^{n+1})=0&& \text{in }\Omega_s,\\
&\frac{\boldsymbol{\eta}^{n+1}-\boldsymbol{\eta}^n}{\tau}=\boldsymbol{\xi}^{n+1}&& \text{in }\Omega_s,\\
&\boldsymbol{\eta}^{n+1}=0 && \text{on }\Sigma_s,\\
&{L}\boldsymbol{\xi}^{n+1} - \beta\Delta_\Gamma\boldsymbol{\xi}^{n+1}- S^{n+1}=\frac{L}{2}(\boldsymbol{u}^n+\boldsymbol{\xi}^n)-\frac{\beta}{2}\Delta_\Gamma(\boldsymbol{u}^{n}+\boldsymbol{\xi}^n)-\frac{1}{2}( F^{n}+S^n)
&& \text{on }\Gamma.
\end{aligned}
\end{equation}
Here, $\Delta_\Gamma$ denotes the Laplace–Beltrami operator on the interface $\Gamma$, while $L$ and $\beta$ are positive artificial parameters. It is worth noting that (\ref{fluid_sub}) and (\ref{structure_sub}) can be solved in parallel, since each subproblem relies solely on data from the previous time step. 
\begin{remark}
    This scheme can be viewed as a generalization of the Robin-Robin loosely coupled scheme proposed in \cite{GUO2027115545}, which is recovered by setting $\beta=0$. As will be shown in Section~\ref{sec:discussion}, the condition $\beta>0$ plays a pivotal role in recovering the optimal temporal convergence.
\end{remark}

We assume that the reformulated problems \eqref{fluid_sub} and \eqref{structure_sub} possess sufficient regularity on the interface. Specifically in the following stability analysis, we assume that $\boldsymbol{u}^n|_\Gamma$ and $\boldsymbol{\xi}^n|_\Gamma$ are in $V_\Gamma:=H^1_0(\Gamma)^d$. $H^1$ regularity assumptions on the interface are widely adopted in studies on loosely coupled schemes for FSI \cite{burman2022stability, burman2025robin, GUO2027115545}. The function spaces associated with fluid and structure are assumed as
\begin{equation}
\begin{aligned}
    &V_f :=\{\boldsymbol{v}\in H^1(\Omega_f)^d, \boldsymbol{v}=0 \text{ on } \Sigma_f, \boldsymbol{v}|_\Gamma\in V_\Gamma\}, \quad Q_f:=L^2(\Omega_f),\\
    &V_s :=\{\boldsymbol{w}\in H^1(\Omega_s)^d, \boldsymbol{w}=0 \text{ on } \Sigma_s, \boldsymbol{w}|_\Gamma\in V_\Gamma\}.
\end{aligned}
\end{equation}
For notational convenience, we use $(\cdot,\cdot)_f$ and $(\cdot,\cdot)_s$ to represent $L^2$ inner product over the fluid and solid domains, respectively, and $\left<\cdot,\cdot\right>$ to denote the integrals over the interface $\Gamma$. Set the following bilinear form:
$$
a_f(\boldsymbol{u},\boldsymbol{v}):=2\mu_f(\mathbb D(\boldsymbol{u}), \mathbb{D}(\boldsymbol{v}))_f,\qquad
a_s(\boldsymbol{\eta},\boldsymbol{w}):=2\mu_s(\mathbb D(\boldsymbol{\eta}), \mathbb{D}(\boldsymbol{w}))_s + \lambda_s(\nabla\cdot\boldsymbol{\eta}, \nabla\cdot\boldsymbol{w})_s.
$$
\textbf{Fluid subproblem:} Find $\boldsymbol{u}^{n+1}$ and $p^{n+1}$ such that for all$ \left(\boldsymbol{v},q\right)\in\boldsymbol{V}_f\times Q_f,$
\begin{equation}
\begin{aligned} &\rho_f \left(\frac{\boldsymbol{u}^{n+1}-\boldsymbol{u}^n}{\tau}, \boldsymbol{v}\right)_f + a_f(\boldsymbol{u}^{n+1}, \boldsymbol{v}) - (p^{n+1}, \nabla\cdot\boldsymbol{v})_f+\left(\nabla\cdot\boldsymbol{u}^{n+1}, q\right)_f +\left<{L}\boldsymbol{u}^{n+1}, \boldsymbol{v}\right> \\
&+\left<\beta\nabla_\Gamma\boldsymbol{u}^{n+1}, \nabla_\Gamma\boldsymbol{v}\right> =\frac{L}{2}\left<\boldsymbol{u}^n +\boldsymbol{\xi}^n, \boldsymbol{v}\right>+\frac{\beta}{2}\left<\nabla_\Gamma(\boldsymbol{u}^n + \boldsymbol{\xi}^n), \nabla_\Gamma\boldsymbol{v}\right>+\frac{1}{2}\left<F^n + S^n,\boldsymbol{v}\right>.
     \end{aligned}
     \label{fluid_variation}
\end{equation}
\textbf{Structure subproblem:} Find $\boldsymbol{\xi}^{n+1}$ and $\boldsymbol{\eta}^{n+1}=\tau\boldsymbol{\xi}^{n+1}+\boldsymbol{\eta}^n$ such that for all $\boldsymbol{w}\in V_s$,
\begin{equation}
     \begin{aligned}
&\rho_s\left(\frac{\boldsymbol{\xi}^{n+1}-\boldsymbol{\xi}^n}{\tau}, \boldsymbol{w}\right)_s + a_s(\boldsymbol{\eta}^{n+1}, \boldsymbol{w})
      +\left<{L}\boldsymbol{\xi}^{n+1}, \boldsymbol{w}\right> +\left<\beta\nabla_\Gamma\boldsymbol{\xi}^{n+1}, \nabla_\Gamma\boldsymbol{w}\right>\\
&=\frac{L}{2}\left<\boldsymbol{u}^n +\boldsymbol{\xi}^n, \boldsymbol{w}\right>+\frac{\beta}{2}\left<\nabla_\Gamma(\boldsymbol{u}^n + \boldsymbol{\xi}^n), \nabla_\Gamma\boldsymbol{w}\right>-\frac{1}{2}\left<F^n + S^n,\boldsymbol{w}\right>.
    \end{aligned}
    \label{structure_variation}
    \end{equation}

\subsection{Stability analysis}
For fixed parameters $L, \beta > 0$ independent of $\tau$, we define the weighted interface inner product and its induced norm on $V_\Gamma$ by
\begin{equation}
    (\boldsymbol{v}, \boldsymbol{w})_{\Gamma,+} = L\left<\boldsymbol{v}, \boldsymbol{w}\right> + \beta\left<\nabla_\Gamma \boldsymbol{v},\nabla_\Gamma \boldsymbol{w}\right>, \qquad \Vert \boldsymbol{v}\Vert^2_{\Gamma, +}=(\boldsymbol{v}, \boldsymbol{v})_{\Gamma, +}.
\end{equation} 
Let $A_\Gamma: V_\Gamma\to(V_\Gamma)'$ be the map associated with $(\cdot,\cdot)_{\Gamma, +}$, defined by
$
\langle A_\Gamma \boldsymbol{v}, \boldsymbol{w}\rangle:=(\boldsymbol{v}, \boldsymbol{w})_{\Gamma, +}.
$
Thus, $A_\Gamma \boldsymbol{v}=L\boldsymbol{v}-\beta\Delta_\Gamma \boldsymbol{v}$ in the variational sense. For $\boldsymbol{g}\in (V_\Gamma)'$, define the weighted negative norm by 
$$
\Vert \boldsymbol{g}\Vert_{\Gamma, -}:=\sup_{0\neq \boldsymbol{w}\in V_\Gamma}\frac{|\langle \boldsymbol{g}, \boldsymbol{w}\rangle|}{\Vert \boldsymbol{w}\Vert_{\Gamma, +}}.
$$
By the Riesz representation theorem, $A_\Gamma$ is an
isometric isomorphism from
$(V_\Gamma,\|\cdot\|_{\Gamma,+})$ onto
$(V_\Gamma',\|\cdot\|_{\Gamma,-})$.
In particular, $A_\Gamma^{-1}$ exists and
\begin{equation}
\|A_\Gamma \boldsymbol v\|_{\Gamma,-}=\|\boldsymbol v\|_{\Gamma,+},
\qquad
\|A_\Gamma^{-1}\boldsymbol g\|_{\Gamma,+}=\|\boldsymbol g\|_{\Gamma,-}.
\label{iso}
\end{equation}
The inner product induced by the weighted dual norm is
therefore defined by polarization. Using the linearity and isometry of $A_\Gamma$ \eqref{iso},
we obtain
\begin{equation}
(\boldsymbol g,\boldsymbol k)_{\Gamma,-}
=(A_\Gamma^{-1}\boldsymbol g,A_\Gamma^{-1}\boldsymbol k)_{\Gamma,+}
=\langle \boldsymbol g,A_\Gamma^{-1}\boldsymbol k\rangle.
\label{negative}
\end{equation}
Throughout the analysis, the interface tractions $F^n$ and
$S^n$ are assumed to be in $V_\Gamma'=H^{-1}(\Gamma)$. For $F^0,S^0\in V_\Gamma'$,
as $A_\Gamma$ maps $V_\Gamma$ into $V_\Gamma'$, the Robin relations imply recursively that $F^n,S^n\in V_\Gamma'$ at every time level.

For simplicity of notation, let $\Vert\cdot\Vert_f$ denote $\Vert\cdot\Vert_{L^2(\Omega_f)}$ and $\Vert\cdot\Vert_s$ denote $\Vert\cdot\Vert_{L^2(\Omega_s)}$. Let $\delta v^n=v^n - v^{n-1}$. In the following, we also introduce the elastic energy of the structure defined by 
$
    \Vert\boldsymbol{\eta}\Vert^2_E:=a_s(\boldsymbol{\eta}, \boldsymbol{\eta})$.
Besides, the polarization identity will be applied in the following analyses.
\begin{equation}
\label{polar}
    2(a-b)a = a^2 - b^2 + (a-b)^2.
\end{equation}
To state the stability result, the following quantities are introduced
\begin{equation*}
  \begin{aligned}
      \mathcal E^n&=\frac{\rho_s}{2}\Vert\boldsymbol{\xi}^n\Vert^2_s+\frac{1}{2}\Vert\boldsymbol{\eta}^n\Vert_E^2+\frac{\rho_f}{2}\Vert\boldsymbol{u}^n\Vert^2_f,\\
      \mathcal D^n&=2\mu_f\tau\Vert\mathbb D(\boldsymbol{u}^n)\Vert^2_f +\frac{\rho_s}{2}\Vert\delta\boldsymbol{\xi}^n\Vert^2_s +\frac{1}{2}\Vert\delta\boldsymbol{\eta}^n\Vert_E^2 + \frac{\rho_f}{2}\Vert\delta\boldsymbol{u}^{n}\Vert^2_f,\\
      \mathcal I^n&=\frac{\tau}{2}\left(\Vert\boldsymbol{u}^{n}\Vert_{\Gamma, +}^2 + \Vert\boldsymbol{\xi}^{n}\Vert_{\Gamma, +}^2+\Vert F^n\Vert_{\Gamma,-}^2+\Vert S^n\Vert_{\Gamma, -}^2\right).
  \end{aligned}
\end{equation*}
 
\begin{theorem}
Let $(\boldsymbol{u}^{n+1}, p^{n+1}, \boldsymbol{\eta}^{n+1}, \boldsymbol{\xi}^{n+1})$ be a sufficiently regular solution of the reformulated systems \eqref{fluid_sub}-\eqref{structure_sub} for $1\le m\le N$. The scheme is unconditionally stable, and the following a priori energy estimate holds
\begin{equation}
    \mathcal{E}^m + \mathcal{I}^m+\sum^m_{n=1}\mathcal{D}^n + \frac{\tau}{4}\sum^{m-1}_{n=0}\left(\Vert\boldsymbol{u}^n-\boldsymbol{\xi}^n\Vert^2_{\Gamma, +}+\Vert F^n-S^n\Vert^2_{\Gamma, -}\right)=\mathcal{E}^0+\mathcal{I}^0.
    \label{stability}
\end{equation}
\end{theorem}
\begin{proof}
    By testing \eqref{fluid_sub} and \eqref{structure_sub} with $\tau(\boldsymbol{u}^{n+1}, p^{n+1}, \boldsymbol{\xi}^{n+1})$, adding the equations together, integrating by parts and applying \eqref{polar}, one yields
    \begin{equation}
\begin{aligned}
        &\frac{\rho_f}{2}\left(\Vert\boldsymbol{u}^{n+1}\Vert^2_f-\Vert\boldsymbol{u}^n\Vert^2_f+\Vert\boldsymbol{u}^{n+1}-\boldsymbol{u}^n\Vert^2_f\right) + 2\mu_f\tau\Vert\mathbb D(\boldsymbol{u}^{n+1})\Vert^2_f\\
        &+\frac{\rho_s}{2}\left(\Vert\boldsymbol{\xi}^{n+1}\Vert^2_s-\Vert\boldsymbol{\xi}^n\Vert^2_s+\Vert\boldsymbol{\xi}^{n+1}-\boldsymbol{\xi}^n\Vert^2_s\right)\\
        &+\frac{1}{2}\left(\Vert\boldsymbol{\eta}^{n+1}\Vert^2_E-\Vert\boldsymbol{\eta}^n\Vert^2_E+\Vert\boldsymbol{\eta}^{n+1}-\boldsymbol{\eta}^n\Vert^2_E\right)\\
        &+\tau\left(\boldsymbol{u}^{n+1}-\frac{1}{2}(\boldsymbol{u}^n+\boldsymbol{\xi}^n), \boldsymbol{u}^{n+1}\right)_{\Gamma, +} + \tau\left(\boldsymbol{\xi}^{n+1}-\frac{1}{2}(\boldsymbol{u}^n+\boldsymbol{\xi}^n), \boldsymbol{\xi}^{n+1}\right)_{\Gamma, +}\\
        &=\frac{\tau}{2}\langle F^n+S^n, \boldsymbol{u}^{n+1}-\boldsymbol{\xi}^{n+1}\rangle_\Gamma.
\end{aligned}
\label{weakform}
\end{equation}
Subtracting two Robin conditions yields
\begin{equation}
    A_\Gamma(\boldsymbol{u}^{n+1}-\boldsymbol{\xi}^{n+1})=(F^n+S^n)-(F^{n+1}+S^{n+1}).
\end{equation}
By \eqref{negative}, the RHS of \eqref{weakform} equals
\begin{equation}
\begin{aligned}
        \frac{\tau}{2}&\left(F^n + S^n, F^n+S^n - F^{n+1} - S^{n+1}\right)_{\Gamma, -}\\
        =&\frac{\tau}{2}\left(\frac{1}{2}\Vert F^n+S^n\Vert^2_{\Gamma, -}-\Vert F^{n+1}\Vert^2_{\Gamma, -} -\Vert S^{n+1}\Vert^2_{\Gamma, -}\right.\\
        &\left.+\Vert\frac{1}{2}(F^n+S^n)-F^{n+1}\Vert^2_{\Gamma, -}+\Vert\frac{1}{2}(F^n+S^n)-S^{n+1}\Vert^2_{\Gamma, -}\right).
\end{aligned}
\label{FS}
\end{equation}
From \eqref{iso}, the last two squares are respectively equal to $\Vert\boldsymbol{u}^{n+1}-\frac{1}{2}(\boldsymbol{u}^{n}+\boldsymbol{\xi}^{n})\Vert^2_{\Gamma, +}$ and $\Vert\boldsymbol{\xi}^{n+1}-\frac{1}{2}(\boldsymbol{u}^{n}+\boldsymbol{\xi}^{n})\Vert^2_{\Gamma, +}$.
For the two interface terms on the LHS, \eqref{polar} gives
\begin{equation}
\begin{aligned}
    \tau\left(\boldsymbol{u}^{n+1}-\frac{1}{2}(\boldsymbol{u}^n+\boldsymbol{\xi}^n), \boldsymbol{u}^{n+1}\right)_{\Gamma, +} + \tau\left(\boldsymbol{\xi}^{n+1}-\frac{1}{2}(\boldsymbol{u}^n+\boldsymbol{\xi}^n), \boldsymbol{\xi}^{n+1}\right)_{\Gamma, +}\\
    =\frac{\tau}{2}\left(\Vert\boldsymbol{u}^{n+1}\Vert^2_{\Gamma, +}+\Vert\boldsymbol{\xi}^{n+1}\Vert^2_{\Gamma, +}-\frac{1}{2}\Vert\boldsymbol{u}^{n}+\boldsymbol{\xi}^n\Vert^2_{\Gamma, +} \right.\\
    \left.+ \Vert\boldsymbol{u}^{n+1}-\frac{1}{2}(\boldsymbol{u}^n + \boldsymbol{\xi}^n)\Vert^2_{\Gamma, +} +\Vert\boldsymbol{\xi}^{n+1}-\frac{1}{2}(\boldsymbol{u}^n + \boldsymbol{\xi}^n)\Vert^2_{\Gamma, +}\right).
    \end{aligned}
\end{equation}
The last two squares cancel exactly with those in \eqref{FS}. Consequently,
\begin{equation}
    \mathcal{E}^{n+1}+\mathcal{D}^{n+1}+\mathcal{I}^{n+1}=\mathcal{E}^n+\frac{\tau}{4}\Vert\boldsymbol{u}^{n}+\boldsymbol{\xi}^n\Vert^2_{\Gamma, +}+\frac{\tau}{4}\Vert F^{n}+S^n\Vert^2_{\Gamma, -}.
\end{equation}
By applying the parallelogram identity to the two norms RHS above, we obtain
\begin{equation}
    \mathcal{E}^{n+1}+\mathcal{D}^{n+1}+\mathcal{I}^{n+1} + \frac{\tau}{4}\Vert\boldsymbol{u}^{n}-\boldsymbol{\xi}^n\Vert^2_{\Gamma, +}+\frac{\tau}{4}\Vert F^{n}-S^n\Vert^2_{\Gamma, -}=\mathcal{E}^n + \mathcal{I}^n.
\end{equation}
Summation immediately yields \eqref{stability}.
\end{proof}
\subsection{Temporal error estimates}
In this section, the exact solutions are evaluated explicitly at $t_n$, e.g. $\boldsymbol{u}(t_n)$, while a superscript instead denotes the numerical approximation, e.g. $\boldsymbol{u}^n$. We denote $\delta\boldsymbol{u}(t_n):=\boldsymbol{u}(t_n)-\boldsymbol{u}(t_{n-1})$, and $\delta F(t_n):=F(t_n)-F(t_{n-1}), n\ge1$. For $n=0$, define the initial difference by $\delta\boldsymbol{u}(t_0):=\tau\boldsymbol{u}_t(0)$, and $\delta F(t_0):=\tau F_t(0)$. Moreover, we denote the second order difference by $\delta^2\boldsymbol{u}(t_n):=\delta\boldsymbol{u}(t_n)-\delta\boldsymbol{u}(t_{n-1})$. To obtain the optimal temporal error, a sufficient set of additional regularity assumption is
\begin{equation}
\begin{aligned}
    &\boldsymbol{u}_{tt}\in L^\infty(0, T; L^2(\Omega_f)^d), ~ \boldsymbol{\xi}_{tt}\in L^\infty(0, T; L^2(\Omega_s)^d),~\boldsymbol{\eta}_{tt}\in L^\infty(\, T; H^1(\Omega_s)^d),\\ 
    &\boldsymbol{u}|_\Gamma \in W^{2, \infty}(0, T; H^{3/2}_0(\Gamma)^d), \quad F\in W^{2, \infty}(0, T; H^{-1}(\Gamma)^d).
\end{aligned}
\label{regularity}
\end{equation}

\subsubsection{Auxiliary variables}
\label{sec: t_aux}
To derive the optimal temporal error, we need to introduce two auxiliary variables $\boldsymbol{\xi}^n_a$ and $\boldsymbol{\eta}_a^n$ for $0\le n\le N$ on the structure side. The construction and corresponding estimates are described in the following two lemmas.
\begin{lemma}
\label{lemma:xi}
For $0\le n\le N$, define the $\boldsymbol{\xi}_a^n$ by
\begin{equation}
        -\Delta\boldsymbol{\xi}_a^n=0 \text{ in } \Omega_s,\qquad
        \boldsymbol{\xi}^n_a=0 \text{ on } \Sigma_s, \qquad
        \boldsymbol{\xi}_a^n = \boldsymbol{g}_a^n \text{ on } \Gamma,
        \label{xi_a}
\end{equation}
where $\boldsymbol{g}_a^n\in V_\Gamma$ such that 
\begin{equation}
    (\boldsymbol{g}_a^n, \boldsymbol{r})_{\Gamma, +}=-2\left<\delta F(t_n), \boldsymbol{r}\right>, \qquad\forall \boldsymbol{r}\in V_\Gamma.
    \label{weak_xia}
\end{equation}
Then, the following estimate holds
\begin{equation}
    \Vert\boldsymbol{\xi}_a^n\Vert_{H^1(\Omega_s)}+\|\boldsymbol{\xi}^n_a\|_{\Gamma, +}\le C\tau\Vert F_t\Vert_{L^\infty(0, T; H^{-1}(\Gamma))}.
\end{equation}
\end{lemma}
\begin{proof}
    Taking $\boldsymbol{r}=\boldsymbol{g}_a^n$ in \eqref{weak_xia} yields 
    $$
    \Vert \boldsymbol{g}_a^n\Vert^2_{\Gamma, +}=-2\left<\delta F(t_n), \boldsymbol{g}_a^n\right>\le2\Vert\delta F(t_n)\Vert_{\Gamma, -}\Vert\boldsymbol{g}_a^n\Vert_{\Gamma, +}.
    $$
    By the equivalence of the weighted interface norm and
the $H^1(\Gamma)$ norm,
$
\|\boldsymbol g_a^n\|_{H^1(\Gamma)}
\le C\|\delta F(t_n)\|_{\Gamma, -}.
$
Since $\boldsymbol g_a^n\in H_0^1(\Gamma)^d$,
its zero extension $\widetilde{\boldsymbol g}_a^n$ to $\partial\Omega_s$ satisfies
\[\|\widetilde{\boldsymbol g}_a^n\|_{H^{1/2}(\partial\Omega_s)} \le C\|\boldsymbol g_a^n\|_{H^1(\Gamma)}.\]
The harmonic extension therefore exists uniquely, and
$$
\|\boldsymbol\xi_a^n\|_{H^1(\Omega_s)}
\le C
\|\widetilde{\boldsymbol g}_a^n\|_{H^{1/2}(\partial\Omega_s)}
\le C\|\delta F(t_n)\|_{\Gamma, -}.
$$
    Finally, the temporal difference estimate
    $$
    \|\delta F(t_n)\|_{\Gamma, -}
    \le C\|\delta F(t_n)\|_{H^{-1}(\Gamma)}\le\tau\,
    \|F_t\|_{L^\infty(0,T;H^{-1}(\Gamma))}
    $$
completes the proof.
\end{proof}
\begin{lemma}
\label{lemma:eta}
    For $0\le n\le N$, define the $\boldsymbol{\eta}_a^n$ by
    \begin{equation}
    \begin{aligned}
        -\nabla\cdot\boldsymbol{\sigma}_s(\boldsymbol{\eta}_a^n)=0 \text{ in } \Omega_s,\qquad
        \boldsymbol{\eta}^n_a=0 \text{ on } \Sigma_s, \\
        \boldsymbol{\sigma_s}(\boldsymbol{\eta}_a^n)\boldsymbol{n}_s\ = 2L\delta\boldsymbol{u}(t_n)-2\beta\Delta_\Gamma\delta\boldsymbol{u}(t_n) \text{ on } \Gamma.
        \end{aligned}
        \label{eta_a}
\end{equation}
Then, the following estimate holds
\begin{equation}
    \Vert\boldsymbol{\eta}_a^n\Vert_{H^1(\Omega_s)}\le C\tau\Vert u_t\Vert_{L^\infty(0, T; H^{3/2}(\Gamma))}.
\end{equation}
\end{lemma}
\begin{proof}
    Set
$
W_s:=\left\{
\boldsymbol w\in H^1(\Omega_s)^d:
\boldsymbol w=0
\text{ on }\Sigma_s
\right\}.
$
For $\boldsymbol w\in W_s$, its interface trace belongs to
$H_{00}^{1/2}(\Gamma)^d$.
The continuity of the surface differential operator and
the trace theorem yield
$$
\begin{aligned}
\left|
\left\langle
2L\delta\boldsymbol u(t_n)
-2\beta\Delta_\Gamma\delta\boldsymbol u(t_n),
\boldsymbol w
\right\rangle_\Gamma
\right|&\le
\left\|
2L\delta\boldsymbol u(t_n)
-2\beta\Delta_\Gamma\delta\boldsymbol u(t_n)
\right\|_{(H_{00}^{1/2}(\Gamma)^d)'}
\|\boldsymbol w\|_{H_{00}^{1/2}(\Gamma)}\\
&\le
C\|\delta\boldsymbol u(t_n)\|_{H^{3/2}(\Gamma)}
\|\boldsymbol w\|_{H^1(\Omega_s)}.
\end{aligned}
$$
Thus the right-hand side is a bounded functional on $W_s$.
Since the elastic bilinear form is continuous and coercive
on $W_s$ by Korn's inequality, the Lax--Milgram theorem
gives a unique solution satisfying
$
\|\boldsymbol{\eta}_a^n\|_{H^1(\Omega_s)}
\le C\|\delta\boldsymbol u(t_n)\|_{H^{3/2}(\Gamma)}.
$
Finally, the temporal difference estimate completes the proof.
\end{proof}

Let $d_\tau\boldsymbol{\xi}_a^n:=(\boldsymbol{\xi}_a^n-\boldsymbol{\xi}_a^{n-1})/\tau$ and $d_\tau\boldsymbol{\eta}_a^n:=(\boldsymbol{\eta}_a^n-\boldsymbol{\eta}_a^{n-1})/\tau$, where $\boldsymbol{\xi}_a^n$ and $\boldsymbol{\eta}_a^n$ are defined in \eqref{xi_a} and \eqref{eta_a}, respectively. We have the following estimate
\begin{lemma}
\label{lemma: dif}
    For $1\le n\le N$, $d_\tau\boldsymbol{\xi}_a^n$ and $d_\tau\boldsymbol{\eta}_a^n$ satisfy
    \begin{equation}
        \Vert d_\tau\boldsymbol{\xi}_a^n\Vert_{H^1(\Omega_s)} + \Vert d_\tau\boldsymbol{\eta}_a^n\Vert_{H^1(\Omega_s)}\le C\tau\left(\Vert\boldsymbol{u}_{tt}\Vert_{L^\infty(0, T; H^{3/2}(\Gamma))} + \|F_{tt}\|_{L^\infty(0, T; H^{-1}(\Gamma))}\right).
    \end{equation}
\end{lemma}
\begin{proof}
    In fact, $d_\tau\boldsymbol{\xi}_a^n$ is the solution of 
    \begin{equation}
        -\Delta d_\tau\boldsymbol{\xi}_a^n=0 \text{ in } \Omega_s,\qquad
        d_\tau\boldsymbol{\xi}^n_a=0 \text{ on } \Sigma_s, \qquad
        d_\tau\boldsymbol{\xi}_a^n = d_\tau\boldsymbol{g}_a^n \text{ on } \Gamma,
\end{equation}
where $d_\tau\boldsymbol{g}_a^n\in V_\Gamma$ such that 
\begin{equation}
    (d_\tau\boldsymbol{g}_a^n, \boldsymbol{r})_{\Gamma, +}=-\frac{2}{\tau}\left<\delta^2 F(t_n), \boldsymbol{r}\right>, \qquad\forall \boldsymbol{r}\in V_\Gamma.
\end{equation}
Similarly, $d_\tau\boldsymbol{\eta}_a^n$ solves
    \begin{equation}
    \begin{aligned}
        -\nabla\cdot\boldsymbol{\sigma}_s(d_\tau\boldsymbol{\eta}_a^n)=0 \text{ in } \Omega_s,\qquad
        d_\tau\boldsymbol{\eta}^n_a=0 \text{ on } \Sigma_s, \\
        \boldsymbol{\sigma_s}(d_\tau\boldsymbol{\eta}_a^n)\boldsymbol{n}_s\ = \frac{2L}{\tau}\delta^2\boldsymbol{u}(t_n)-\frac{2\beta}{\tau}\Delta_\Gamma\delta^2\boldsymbol{u}(t_n) \text{ on } \Gamma.
        \end{aligned}
\end{equation}
Together with the temporal estimate for $\delta^2\boldsymbol{u}(t_n)$ and $\delta^2F(t_n)$, the rest of the proof follows the same lines as that of Lemma \ref{lemma:xi} and Lemma \ref{lemma:eta}.
\end{proof}

\subsubsection{Error estimates}
Define $e^n_u=\boldsymbol{u}(t_n)-\boldsymbol{u}^n$, and analogously $e^n_p, e^n_\eta, e^n_\xi, e^n_F, e^n_S$. Introduce the backward Euler residuals
$
r^n_u = d_\tau\boldsymbol{u}(t_n)-\boldsymbol{u}_t(t_n)
$,
and analogously $r^n_\xi, r^n_\eta$. By regularity assumptions \eqref{regularity}, Taylor's formula implies 
\begin{equation}
\begin{aligned}
    \Vert r^n_u\Vert_f&\le \tau\Vert\boldsymbol{u}_{tt}\Vert_{L^\infty(0,T; L^2(\Omega_f))}, &
    \Vert r^n_\xi\Vert_s&\le \tau\Vert\boldsymbol{\xi}_{tt}\Vert_{L^\infty(0,T; L^2(\Omega_s))},\\
    \Vert r^n_\eta\Vert_s&\le \tau\Vert\boldsymbol{\eta}_{tt}\Vert_{L^\infty(0,T; L^2(\Omega_s))}.
\end{aligned}
    \label{taylor}
\end{equation}
The bulk errors then satisfy
\begin{subequations}
\begin{align}
        &\rho_fd_\tau e^n_u-\nabla\cdot\boldsymbol{\sigma}_f(e^n_u,e^n_p)=\rho_fr^n_u, \qquad
        \nabla\cdot e^n_u=0 \quad\text{ on } \Omega_f,
        \label{bulk_f_o}
        \\
        &\rho_sd_\tau e^n_\xi - \nabla\cdot\boldsymbol{\sigma}_s(e^n_\eta)=\rho_sr^n_\xi,\qquad
        d_\tau e^n_\eta=e^n_\xi + r^n_\eta\quad\text{ on } \Omega_s.
        \label{bulk_s_o}
\end{align}
\end{subequations}
Subtracting the numerical Robin conditions from the exact ones gives the following identities
\begin{align*}
    A_\Gamma e^n_u + e^n_F = \frac{1}{2}A_\Gamma(e^{n-1}_u + e^{n-1}_\xi)+ \frac{1}{2}(e^{n-1}_F+e^{n-1}_S)+A_\Gamma\delta\boldsymbol{u}(t_n)+\delta F(t_n),\\
    A_\Gamma e^n_\xi - e^n_S = \frac{1}{2}A_\Gamma(e^{n-1}_u + e^{n-1}_\xi) - \frac{1}{2}(e^{n-1}_F+e^{n-1}_S) +A_\Gamma\delta\boldsymbol{u}(t_n)-\delta F(t_n).
\end{align*}
Use the auxiliary variables $\boldsymbol{\xi}^n_a$ and $\boldsymbol{\eta}^n_a$ defined in Lemma \ref{lemma:xi} and Lemma \ref{lemma:eta}, and set
\begin{equation}
\begin{aligned}
    &\tilde{e}^n_u = e^n_u, \qquad \tilde{e}^n_p=e^n_p, \qquad \tilde{e}^n_F=e^n_F\\
    &\tilde{e}^n_\xi = e^n_\xi - \boldsymbol{\xi}_a^n, \quad \tilde{e}^n_\eta=e^n_\eta - \boldsymbol{\eta}_a^n, \quad \tilde{e}^n_S=e^n_S + 2(L-\beta\Delta_\Gamma)\delta\boldsymbol{u}(t_n).
    \end{aligned}
    \label{tilde}
\end{equation}
Since $\nabla\cdot\boldsymbol{\sigma}_s(\eta^n_a)=0$, the bulk errors \eqref{bulk_f_o} and \eqref{bulk_s_o} are reformulated as
\begin{subequations}
\begin{align}
        &\rho_fd_\tau \tilde{e}^n_u-\nabla\cdot\boldsymbol{\sigma}_f(\tilde{e}^n_u,\tilde{e}^n_p)=\rho_fr^n_u, ~~\qquad
        \nabla\cdot \tilde{e}^n_u=0 ~\text{ on } \Omega_f,
        \label{fluid_tilde}\\
        &\rho_sd_\tau \tilde{e}^n_\xi - \nabla\cdot\boldsymbol{\sigma}_s(\tilde{e}^n_\eta)=\rho_s(r^n_\xi-d_\tau\boldsymbol{\xi}_a^n),~
        d_\tau \tilde{e}^n_\eta=\tilde{e}^n_\xi + r^n_\eta +\boldsymbol{\xi}_a^n - d_\tau\boldsymbol{\eta}_a^n~\text{ on } \Omega_s,
    \label{structure_tilde}
\end{align}
\end{subequations}
with the interface conditions
\begin{subequations}
    \begin{align}
    A_\Gamma\tilde{e}^n_u + \tilde{e}^n_F = \frac{1}{2}A_\Gamma(\tilde{e}^{n-1}_u + \tilde{e}^{n-1}_\xi)+ \frac{1}{2}(\tilde{e}^{n-1}_F+\tilde{e}^{n-1}_S)+A_\Gamma\delta^2\boldsymbol{u}(t_n)+\delta^2 F(t_n),\label{au_int1}\\
    A_\Gamma\tilde{e}^n_\xi - \tilde{e}^n_S = \frac{1}{2}A_\Gamma(\tilde{e}^{n-1}_u + \tilde{e}^{n-1}_\xi)- \frac{1}{2}(\tilde{e}^{n-1}_F+\tilde{e}^{n-1}_S) -A_\Gamma\delta^2\boldsymbol{u}(t_n)+\delta^2 F(t_n).\label{au_int2}
\end{align}
\end{subequations}
We introduce following quantities for temporal error estimates
$$
\begin{aligned}
    &\mathcal R:=\Vert\boldsymbol{u}_{tt}\Vert^2_{L^\infty(0, T; L^2(\Omega_f))} + \Vert\boldsymbol{\eta}_{tt}\Vert^2_{L^\infty(0, T; H^1(\Omega_s))} + \Vert\boldsymbol{\xi}_{tt}\Vert^2_{L^\infty(0, T; L^2(\Omega_s))} \\
    &~~~~+ \Vert\boldsymbol{u}_t\Vert^2_{L^\infty(0, T; H^{3/2}(\Gamma))} + \Vert\boldsymbol{u}_{tt}\Vert^2_{L^\infty(0, T; H^{3/2}(\Gamma))} + \Vert F\Vert^2_{W^{2, \infty}(0, T; H^{-1}(\Gamma))}.
\end{aligned}
$$
\begin{equation*}
  \begin{aligned}
      \mathcal E_e^n&=\frac{\rho_s}{2}\Vert e_\xi^n\Vert^2_s+\frac{1}{2}\Vert e_\eta^n\Vert_E^2+\frac{\rho_f}{2}\Vert e_u^n\Vert^2_f,\\
      \mathcal D_e^n&=2\mu_f\tau\Vert\mathbb D(e_u^n)\Vert^2_f +\frac{\rho_s}{2}\Vert\delta e_\xi^n\Vert^2_s +\frac{1}{2}\Vert\delta e_\eta^n\Vert_E^2 + \frac{\rho_f}{2}\Vert\delta e_u^{n}\Vert^2_f,\\
      \mathcal I_e^n&=\frac{\tau}{2}\left(\Vert e_u^{n}\Vert_{\Gamma, +}^2 + \Vert e_\xi^{n}\Vert_{\Gamma, +}^2+\Vert e_F^n\Vert_{\Gamma,-}^2+\Vert e_S^n\Vert_{\Gamma, -}^2\right).
  \end{aligned}
\end{equation*}
For any error tuple use $\mathcal{E}^n_{\tilde{e}}, \mathcal{D}^n_{\tilde{e}}, \mathcal{I}^n_{\tilde{e}}$ for quantities above with the corresponding auxiliary errors introduced in \eqref{tilde}. We have the following temporal error estimate
\begin{theorem}
    For fixed $L, \beta>0$, the solution of \eqref{fluid_sub}-\eqref{structure_sub}$ (\boldsymbol{u}^n, p^n, \boldsymbol{\eta}^n, \boldsymbol{\xi}^n)$ has the following error bound:
    \begin{equation}
        \max_{0\le m\le N}(\mathcal{E}_e^m+\mathcal{I}_e^m)\le CT\tau^2\mathcal{R}.
    \end{equation}
\end{theorem}
\begin{proof}
    By testing \eqref{fluid_tilde} and \eqref{structure_tilde} with $\tau(\tilde{e}_u^n, \tilde e_p^n,\tilde e_\xi^n)$, adding the equations together, integrating by parts and applying \eqref{polar}, one yields
    \begin{equation}
\begin{aligned}
&\mathcal{E}_{\tilde e}^n - \mathcal{E}_{\tilde e}^{n-1} + \mathcal{D}^n_{\tilde e}
= \tau\rho_f(r_u^n, \tilde{e}_u^n)_f + \tau\rho_s(r_\xi^n-d_\tau\boldsymbol{\xi}_a^n, \tilde e^n_\xi)_s \\ &\quad{}+ \tau a_s(r_\eta^n+\boldsymbol{\xi}_a^n-d_\tau\boldsymbol{\eta}_a^n, \tilde{e}_\eta^n) + \tau\langle\tilde{e}^n_F, \tilde{e}_u^n\rangle_\Gamma - \tau\langle\tilde{e}^n_S, \tilde{e}_\xi^n\rangle_\Gamma \\
&\le \tau \sqrt{2\mathcal{E}_{\tilde{e}}^n}\underbrace{\left(\rho_f\|r^n_u\|^2_f+\rho_s\|r^n_\xi-d_\tau\boldsymbol{\xi}^n_a\|^2_s+\|r^n_\eta+\boldsymbol{\xi}^n_a-d_\tau\boldsymbol{\eta}^n_a\|^2_E\right)^{1/2}}_{=: G^n}\\ &\quad{}+ \tau\langle\tilde{e}^n_F, \tilde{e}_u^n\rangle_\Gamma - \tau\langle\tilde{e}^n_S, \tilde{e}_\xi^n\rangle_\Gamma.
\end{aligned}
\label{temp1}
    \end{equation}
    The last inequality follows by the Cauchy inequality. By applying the parallelogram identity, the isometry properties \eqref{iso} along with the auxiliary interface conditions \eqref{au_int1}-\eqref{au_int2}, the last two terms above gives
    \begin{equation}
        \begin{aligned}
        \tau\langle\tilde{e}^n_F, \tilde{e}_u^n\rangle_\Gamma - \tau\langle\tilde{e}^n_S, \tilde{e}_\xi^n\rangle_\Gamma&=\frac{\tau}{2}\left(\|A_\Gamma\tilde{e}_u^n+\tilde{e}_F^n\|^2_{\Gamma, -}+\|A_\Gamma\tilde{e}_\xi^n-\tilde{e}_S^n\|^2_{\Gamma, -}\right) - \mathcal{I}_{\tilde e}^n\\
        &=\frac{\tau}{4}\|(L-\beta\Delta_\Gamma)(\tilde{e}_u^{n-1}+\tilde{e}_\xi^{n-1})+2\delta^2F(t_n)\|_{\Gamma, -}^2 \\ &+ \frac{\tau}{4}\|\tilde{e}_F^{n-1}+\tilde{e}_S^{n-1}+2(L-\beta\Delta_\Gamma)\delta^2\boldsymbol{u}(t_n)\|_{\Gamma, -}^2-\mathcal{I}_{\tilde e}^n
    \end{aligned}
    \end{equation}
    The triangle inequality in the product of two Hilbert spaces along with the isometry properties again imply that
    \begin{equation}
    \begin{aligned}
    &\left(\frac{\tau}{4}\|A_\Gamma(\tilde{e}_u^{n-1}+\tilde{e}_\xi^{n-1})+2\delta^2F(t_n)\|_{\Gamma, -}^2+ \frac{\tau}{4}\|\tilde{e}_F^{n-1}+\tilde{e}_S^{n-1}+2A_\Gamma\delta^2\boldsymbol{u}(t_n)\|_{\Gamma, -}^2
\right)^{1/2}\\
    &\le\left(\frac{\tau}{4}\|\tilde{e}_u^{n-1}+\tilde{e}_\xi^{n-1}\|_{\Gamma,+}^2+\frac{\tau}{4}\|\tilde{e}_F^{n-1}+\tilde{e}_S^{n-1}\|_{\Gamma,-}^2\right)^{1/2} \\ &\quad{}+ \sqrt{\tau}\left(\|\delta^2 F(t_n)\|^2_{\Gamma, -} + \|\delta^2\boldsymbol{u}(t_n)\|^2_{\Gamma, +}\right)^{1/2}\\
    &\le \sqrt{\mathcal{I}_{\tilde e}^{n-1}} + \sqrt{\tau}\left(\|\delta^2 F(t_n)\|^2_{\Gamma, -} + \|\delta^2\boldsymbol{u}(t_n)\|^2_{\Gamma, +}\right)^{1/2} =:  \sqrt{\mathcal{I}_{\tilde e}^{n-1}} + b^n.
    \end{aligned}
    \label{temp3}
    \end{equation}
    Combining \eqref{temp1}-\eqref{temp3} gives
    $$
        \mathcal{E}_{\tilde{e}}^n + \mathcal{I}_{\tilde{e}}^n\le\left(\sqrt{\mathcal{E}_{\tilde{e}}^{n-1} + \mathcal{I}_{\tilde{e}}^{n-1}}+b^n\right)^2 + \tau\sqrt{2}G^n\sqrt{\mathcal{E}_{\tilde{e}}^{n} + \mathcal{I}_{\tilde{e}}^n}.
    $$
    Note that the elementary implication $x^2\le a^2 + bx\Rightarrow x\le a + b$ for $x, a, b\ge 0$. Summation from 1 to $m$ yields
    \begin{equation}
        \sqrt{\mathcal{E}_{\tilde{e}}^m + \mathcal{I}_{\tilde{e}}^m}\le \sqrt{\mathcal{E}_{\tilde{e}}^0 + \mathcal{I}_{\tilde{e}}^0} + \sum^m_{n=1}b^n + \tau\sqrt{2}\sum^m_{n=1}G^n.
    \end{equation}
From Lemma \ref{lemma:xi} - Lemma \ref{lemma: dif} and \eqref{taylor}, we have 
$$
\sqrt{\mathcal{E}_{\tilde{e}}^0 + \mathcal{I}_{\tilde{e}}^0}\le C\tau\mathcal{R}^{1/2}, \quad \sum^m_{n=1}b^n\le CT\tau^{3/2}\mathcal{R}^{1/2}, \quad \tau\sum^m_{n=1}G^n\le CT\tau\mathcal{R}^{1/2}.$$
By applying Lemma \ref{lemma:xi} and Lemma \ref{lemma:eta} again, the triangle inequality gives
\begin{equation}
    \mathcal{E}_e^m+\mathcal{I}_e^m\le CT\tau^2\mathcal{R} \qquad 0\le m\le N.
\end{equation}
\end{proof}
\subsection{Discussions on the case where $\beta=0$}\label{sec:discussion}
We now address \ref{Q2} for the case $\beta=0$. The following discussion also applies to the scheme proposed in \cite{burman2025robin}. For fixed $L>0$, the stability argument remains valid with $\|\boldsymbol{v}\|_{\Gamma, +}^2=L\|\boldsymbol{v}\|^2_{L^2(\Gamma)}$ and $\|\boldsymbol{g}\|^2_{\Gamma, -}=L^{-1}\|\boldsymbol{g}\|^2_{L^2(\Gamma)}$, thereby recovering the stability result established in \cite{GUO2027115545}. The essential difficulty occurs in Lemma~\ref{lemma:xi}. When $\beta=0$, \eqref{weak_xia} gives $\boldsymbol{g}^n_a=-2L^{-1}\delta F(t_n)$, so the $L^2(\Gamma)$ bound on $\delta F$ yields only an $L^2(\Gamma)$ bound on $\boldsymbol{g}^n_a$. However, bounding the harmonic lifting in $H^1(\Omega_s)^d$ requires control of $\boldsymbol{g}^n_a$ in $H^{1/2}_{00}(\Gamma)^d$. For $\beta>0$, this requirement follows from the stronger $H^1_0(\Gamma)$ bound in Lemma~\ref{lemma:xi}. The bulk $H^1$ bound is essential because $\boldsymbol{\xi}_a^n$ enters the elastic energy defect in \eqref{temp1}.

For $\beta=0$, it therefore suffices to assume $\delta F(t_n)\in H^{1/2}_{00}(\Gamma)^d$. This is a strong requirement in practice, as it involves compatibility with the zero data on $\partial\Omega_s\setminus\Gamma$. Only smoothness along $\Gamma$ does not guarantee it. The boundedness of the lifting and the temporal difference estimates therefore give
$$
\|\boldsymbol{\xi}_a^n\|_{H^1(\Omega_s)}\le C\|\delta F(t_n)\|_{H^{1/2}_{00}(\Gamma)}\le C\tau\|F_t\|_{L^\infty(0, T; H^{1/2}_{00}(\Gamma))}.
$$
The boundary load in Lemma~\ref{lemma:eta} reduces to $2L\delta\boldsymbol u(t_n)$, and the estimates for $\boldsymbol\eta_a^n$ and $d_\tau\boldsymbol\eta_a^n$ remain valid under the existing regularity assumptions. Thus, $\beta>0$ supplies the interface regularity needed for this lifting, while the above additional assumptions allow the argument to carry over to $\beta=0$. For closed or periodic interfaces, the same reasoning applies with the corresponding $H^{1/2}$ trace space in place of $H^{1/2}_{00}(\Gamma)$, as there is no endpoint compatibility condition. When $\Gamma=\partial\Omega_s$, the auxiliary elasticity problem in \eqref{eta_a} becomes a pure Neumann problem. A suitable source term $\boldsymbol{b}^n$ is needed to balance the boundary load $\langle
2L\delta\boldsymbol u(t_n)
-2\beta\Delta_\Gamma\delta\boldsymbol u(t_n),
\boldsymbol w\rangle_\Gamma$. The resulting bulk residual is of order $\mathcal O(\tau)$, therefore ensuring the existence of $\boldsymbol{\eta}^n_a$, and also preserving the temporal convergence order. Numerical experiments in Section~\ref{numerical} will support this recovery of optimal temporal convergence for $\beta=0$.

\section{Fully discrete error estimates}
In this section, we study the FEM discretization of the proposed scheme. We assume the solution of the FSI system \eqref{fsi_problem} is sufficiently smooth. Specifically, a sufficient set of regularity is
\begin{equation}
    \begin{aligned}
        \boldsymbol{u}\in W^{2, \infty}(0, T; H^{k+1}(\Omega_f)^d), \qquad \boldsymbol{\eta}\in W^{3, \infty}(0, T; H^{k+1}(\Omega_s)^d),\\
        \boldsymbol{u}|_\Gamma\in W^{2, \infty}(0, T; H^{3/2}(\Gamma)^d), \qquad F\in W^{2, \infty}(0, T; H^{-1}(\Gamma)^d).
    \end{aligned}
    \label{discrete_assump}
\end{equation}
Let $\mathcal{T}_h$ be a shape-regular, quasi-uniform, fitted triangulation of the two domains, with matching faces on $\Gamma$. Let
$
V_{f, h}\subset V_f, \quad V_{s, h}\subset V_s, \quad Q_{f,h}\subset Q_f
$
be conforming finite element spaces satisfying the desired inf-sup condition and approximation properties:
\begin{align*}
   & \|q_h\|_f\le \sup_{\substack{\boldsymbol{v}_h\in V_{f, h}\\v_h\neq0}}\frac{(q_h, \nabla\cdot\boldsymbol{v}_h)}{\|\nabla\boldsymbol{v}_h\|_f} \quad \forall q_h\in Q_{f, h}, \quad \inf_{q_h\in Q_{f, h}}\|q-q_h\|_f\le Ch^{k}\|q\|_{H^k(\Omega_f)},\\
    &\inf_{\boldsymbol{v}_h\in V_{f, h}}\left(\|\boldsymbol{v}-\boldsymbol{v}_h\|_f+h\|\boldsymbol{v}-\boldsymbol{v}_h\|_{H^1(\Omega_f)}\right)\le Ch^{k+1}\|\boldsymbol{v}\|_{H^{k+1}(\Omega_f)},\\
        &\inf_{\boldsymbol{w}_h\in V_{s, h}}\left(\|\boldsymbol{w}-\boldsymbol{w}_h\|_s+h\|\boldsymbol{w}-\boldsymbol{w}_h\|_{H^1(\Omega_s)}\right)\le Ch^{k+1}\|\boldsymbol{w}\|_{H^{k+1}(\Omega_s)},
\end{align*}
for $\boldsymbol{v}\in H^{k+1}(\Omega_f)^d$, $q\in H^k(\Omega_f)$ and $\boldsymbol{w}\in H^{k+1}(\Omega_s)$. We also assume that $V_{f, h}$ and $V_{s, h}$ share the same nodal degrees of freedom on $\Gamma$, and two finite element functions $\boldsymbol{v}_h\in V_{f,h}$ and $\boldsymbol{w}_h\in V_{s, h}$ coincide on $\Gamma$ if and only if their nodal values agree at all nodes on the interface. Thus, the interface trace spaces coincide:
$$
\Lambda_h:=V_{f, h}|_\Gamma = V_{s, h}|_\Gamma \subset V_\Gamma.
$$
On $\Lambda_h$, define $A_{\Gamma, h}: \Lambda_h\to\Lambda_h'$ by $\left< A_{\Gamma, h}\boldsymbol{\phi}_h, \boldsymbol\psi_h\right>=(\boldsymbol{\phi}_h, \boldsymbol{\psi}_h)_{\Gamma, +}$. The corresponding discrete negative norm is therefore
$$
\|\boldsymbol{g}_h\|_{\Gamma, -, h}=\sup_{0\neq\boldsymbol{\phi}_h\in\Lambda_h}\frac{|\left<\boldsymbol{g}_h, \boldsymbol{\phi}_h\right>|}{\|\boldsymbol{\phi}_h\|_{\Gamma, +}}.
$$

The fully discrete form of our proposed scheme is: for $1\le n\le N$, find $(\boldsymbol{u}_h^n, p^n_h, \boldsymbol{\eta}^n_h, \boldsymbol{\xi}^n_h)\in V_{f, h}\times Q_{f, h}\times V_{s, h}\times V_{s, h}$ such that
\begin{subequations}
\label{discrete}
\begin{align}
\rho_f(d_\tau\boldsymbol{u}^n_h,\boldsymbol{v}_h)_f
+a_f(\boldsymbol{u}^n_h,\boldsymbol{v}_h)
-(p_h^n,\nabla\cdot\boldsymbol{v}_h)_f
+(\nabla\cdot\boldsymbol{u}^n_h,q_h)_f
&=\left<F^n_h,\boldsymbol{v}_h\right>,
\label{eq:fluid}\\
\rho_s(d_\tau\boldsymbol{\xi}^n_h,\boldsymbol{w}_h)_s
+a_s(\boldsymbol{\eta}_h^n,\boldsymbol{w}_h)
&=-\left<S^n_h,\boldsymbol{w}_h\right>,
\label{eq:solid}\\
d_\tau\boldsymbol{\eta}^n_h
&=\boldsymbol{\xi}^n_h.
\label{eq:kinematic}
\end{align}
\end{subequations}
for all $(\boldsymbol{v}_h, q_h, \boldsymbol{w}_h)\in V_{f, h}\times Q_{f,h}\times V_{s, h}$, where the general Robin conditions are imposed in $(\Lambda_h)'$
\begin{subequations}
\label{discrete_robin}
    \begin{align}
        A_{\Gamma,h}\boldsymbol{u}^n_h+F^n_h=\frac{1}{2}A_{\Gamma,h}(\boldsymbol{u}^{n-1}_h+\boldsymbol{\xi}^{n-1}_h)+\frac{1}{2}(F^{n-1}_h+S^{n-1}_h),\\
        A_{\Gamma,h}\boldsymbol{\xi}^n_h-S^n_h=\frac{1}{2}A_{\Gamma,h}(\boldsymbol{u}^{n-1}_h+\boldsymbol{\xi}^{n-1}_h)-\frac{1}{2}(F^{n-1}_h+S^{n-1}_h).
    \end{align}
\end{subequations}
The initialization will be discussed later in Section~\ref{sec:initialization}.
\subsection{Dynamic Ritz projection}
To obtain optimal-order convergence in the $L^2$ norm, we employ the dynamic Ritz projection introduced in \cite{burman2025dynamic}. We define the following projection for the present elasticity model and specify the approximation properties assumed in the subsequent error analysis. Find $(R_h\boldsymbol{u}, R_hp, R_h\boldsymbol{\eta})\in V_{f,h}\times Q_{f, h}\times V_{s, h}$ satisfying the weak formulation 
\begin{equation}
    \begin{aligned}
        a_s(R_h\boldsymbol{\eta}-\boldsymbol{\eta}, \boldsymbol{w}_h)+(R_h\boldsymbol{u}-\boldsymbol{u}, \boldsymbol{v}_h)_f + a_f(R_h\boldsymbol{u}-\boldsymbol{u}, \boldsymbol{v}_h)\\
        - (R_hp-p, \nabla\cdot\boldsymbol{v}_h)_f + (\nabla\cdot(R_h\boldsymbol{u}-\boldsymbol{u}), q_h)_f = 0,\\
        \partial_tR_h\boldsymbol{\eta}=R_h\boldsymbol{u}, \qquad R_h\boldsymbol{\eta}(0)=I_h\boldsymbol{\eta}
         \qquad \text{on }\Gamma,
    \end{aligned}
    \label{dynamic}
\end{equation}
for all $(\boldsymbol{v}_h, q_h, \boldsymbol{w}_h)\in V_{f,h}\times Q_{f, h}\times V_{s, h}$ such that $\boldsymbol{v}_h=\boldsymbol{w}_h$ on $\Gamma$, where $I_h$ denotes the Lagrange interpolation operator. 
\begin{remark}
The dynamic Ritz projection was originally developed for a Stokes–wave system. Under analogous sufficiently strong regularity assumptions, the existence, uniqueness, and approximation estimates of this projection can be established following essentially the same arguments as in \cite{burman2025dynamic}. However, the change in the structural operator and boundary conditions may affect the required regularity, particularly when the interface meets the clamped outer boundary; see also \cite[Remark~2.1]{burman2025dynamic}. Accordingly, we assume throughout this section that \eqref{dynamic} is well posed and that the following estimates \eqref{dynamic_1}-\eqref{dynamic_2} hold. These projection estimates are imposed in addition to the solution regularity in \eqref{discrete_assump}. Our focus is to use this approximation framework to establish fully discrete error estimates. Developing the corresponding approximation theory for elasticity under reduced regularity is beyond the scope of the present work and is left for future research.
\end{remark}

\begin{assumption}(\cite[Theorem~2.2]{burman2025dynamic})
    The problem \eqref{dynamic} determines a unique solution $(R_h\boldsymbol{u}, R_hp,R_h\boldsymbol{\eta})\in V_{f,h}\times Q_{f, h}\times V_{s, h}$, called the dynamic Ritz projection of the solution. Moreover, this projection has the following approximation properties:
    \begin{align}
        &\sum^2_{j=0}\left(\|\partial^j_t(R_h\boldsymbol{u}-\boldsymbol{u})\|_{L^\infty(0, T; H^1(\Omega_f))}+\|\partial^j_t(R_h\boldsymbol{\eta}-\boldsymbol{\eta})\|_{L^\infty(0, T; H^1(\Omega_s))}\right)\le Ch^k,
        \label{dynamic_1} \\
        &\sum^2_{j=0}\left(\|\partial^j_t(R_h\boldsymbol{u}-\boldsymbol{u})\|_{L^\infty(0, T; L^2(\Omega_f))}+\|\partial^j_t(R_h\boldsymbol{\eta}-\boldsymbol{\eta})\|_{L^\infty(0, T; L^2(\Omega_s))}\right)\le Ch^{k+1}.
        \label{dynamic_2}
    \end{align}
\end{assumption}
\subsection{Error equations}
Unlike monolithic solvers, loosely coupled schemes explicitly involve interface stress terms on the interface. Let $\mathcal L_s:\Lambda_h\to V_{s, h}$ be a linear lifting operator satisfying 
\begin{equation}
\mathcal{L}_s\boldsymbol{\phi}_h|_\Gamma=\boldsymbol{\phi}_h,\qquad\|\mathcal{L}_s\boldsymbol{\phi}_h\|_{H^1(\Omega_s)}\le C\|\boldsymbol{\phi}_h\|_{H_{00}^{1/2}(\Gamma)},\qquad\forall\boldsymbol{\phi}_h\in\Lambda_h.
    \label{lifting}
\end{equation}
Set $\boldsymbol{\lambda}_h\in \Lambda_h'$ defined as
\begin{equation}
    \left<\boldsymbol{\lambda}_h, \boldsymbol\phi_h\right>=-a_s(R_h\boldsymbol{\eta}-\boldsymbol{\eta}, \mathcal{L}_s\boldsymbol{\phi}_h), \qquad\forall\boldsymbol{\phi}_h\in\Lambda_h.
    \label{structure_proj}
\end{equation}
This functional is well-defined independent of $\mathcal{L}_s$. In fact, choosing $\boldsymbol{v}_h=0, q_h=0$ in \eqref{dynamic} gives $a_s(R_h\boldsymbol{\eta}-\boldsymbol{\eta}, \boldsymbol{w}_h)=0$ if $\boldsymbol{w}_h|_\Gamma=0$. Let $\mathcal{L}_{s1}$ and $\mathcal{L}_{s2}$ be linear lifting operators satisfying $\mathcal{L}_{s1}\boldsymbol{\phi}_h|_\Gamma=\mathcal{L}_{s2}\boldsymbol{\phi}_h|_\Gamma$. Then,
$
a_s(R_h\boldsymbol{\eta}-\boldsymbol{\eta}, (\mathcal{L}_{s1} - \mathcal{L}_{s2})\boldsymbol{\phi}_h)=0
$
, which implies that
$$
-a_s(R_h\boldsymbol{\eta}-\boldsymbol{\eta}, \mathcal{L}_{s1}\boldsymbol{\phi}_h)=\left<\boldsymbol{\lambda}_h, \boldsymbol{\phi}_h\right>=-a_s(R_h\boldsymbol{\eta}-\boldsymbol{\eta}, \mathcal{L}_{s2}\boldsymbol{\phi}_h).
$$
By taking $q_h=0$ in \eqref{dynamic},
\begin{equation}
    \left<\boldsymbol{\lambda}_h, \boldsymbol{v}_h\right>=(R_h\boldsymbol{u}-\boldsymbol{u}, \boldsymbol{v}_h)_f + a_f(R_h\boldsymbol{u}-\boldsymbol{u}, \boldsymbol{v}_h) - (R_hp-p, \nabla\cdot\boldsymbol{v}_h)_f.
    \label{fluid_proj}
\end{equation}
Denote $R_h\cdot^n$ for $R_h\cdot(t_n)$, and $\boldsymbol\lambda_h^n$ for $\boldsymbol\lambda_h(t_n)$. \eqref{fluid_proj} and the exact solution yield
\begin{equation}
\begin{aligned}
    \rho_f(d_\tau R_h\boldsymbol{u}^n,\boldsymbol{v}_h)_f+a_f(R_h\boldsymbol{u}^n,\boldsymbol{v_h}) - (R_hp^n,\nabla\cdot\boldsymbol{v}_h)_f\\
    =\rho_f(d_\tau R_h\boldsymbol{u}^n - \partial_t\boldsymbol{u}(t_n), \boldsymbol{v}_h)_f+(\boldsymbol{u}(t_n)-R_h\boldsymbol{u}^n,\boldsymbol{v}_h)_f+\left<F(t_n)+\boldsymbol{\lambda}_h^n, \boldsymbol{v}_h\right>.
\end{aligned}
\end{equation}
Similarly, from \eqref{structure_proj} together with the exact solution,
\begin{equation}
    \begin{aligned}
        \rho_s(d_\tau R_h\boldsymbol{\xi}^n, \boldsymbol{w}_h)_s+a_s(R_h\boldsymbol{\eta}^n, \boldsymbol{w}_h) &= \rho_s(d_\tau R_h\boldsymbol{\xi}^n-\partial_t\boldsymbol{\xi}(t_n), \boldsymbol{w}_h)-\left<F(t_n)+\boldsymbol{\lambda}_h^n, \boldsymbol{w}_h\right>\\
        d_\tau R_h\boldsymbol{\eta}^n&=R_h\boldsymbol{\xi}^n+(d_\tau R_h\boldsymbol{\eta}^n - R_h\boldsymbol{\xi}^n).
    \end{aligned}
\end{equation}
Let
$$
\begin{aligned}
    &B^n_u=\rho_f(d_\tau R_h\boldsymbol{u}^n - \partial_t\boldsymbol{u}(t_n))+(\boldsymbol{u}(t_n)-R_h\boldsymbol{u}^n),\\
    &B^n_\xi= \rho_s(d_\tau R_h\boldsymbol{\xi}^n-\partial_t\boldsymbol{\xi}(t_n)), \qquad B^n_\eta= d_\tau R_h\boldsymbol{\eta}^n - R_h\boldsymbol{\xi}^n,\\
    &e^n_{u,h}=R_h\boldsymbol{u}^n-\boldsymbol{u}^n_h, \qquad e^n_{\xi,h}=R_h\boldsymbol{\xi}^n-\boldsymbol{\xi}^n_h, \qquad e^n_{\eta,h}=R_h\boldsymbol{\eta}^n-\boldsymbol{\eta}^n_h,\\
    & e_{F,h}^n=F(t_n)+\boldsymbol{\lambda}_h^n-F^n_h, \qquad e_{S,h}^n=S(t_n)+\boldsymbol{\lambda}_h^n-S_h^n.
\end{aligned}
$$
The error equations are shown as follows:
\begin{subequations}
\label{error_equation}
    \begin{align}
        \rho_f(d_\tau e^n_{u,h},\boldsymbol{v}_h)_f
+a_f(e^n_{u,h},\boldsymbol{v}_h)
-(e^n_{p,h},\nabla\cdot\boldsymbol{v}_h)_f
&=\left<e^n_{F,h},\boldsymbol{v}_h\right> + (B^n_u, \boldsymbol{v}_h)_f,
\\
(\nabla\cdot e^n_{u,h},q_h)_f &= 0,\\
\rho_s(d_\tau e^n_{\xi,h},\boldsymbol{w}_h)_s
+a_s(e^n_{\eta,h},\boldsymbol{w}_h)
&=-\left<e^n_{S,h},\boldsymbol{w}_h\right> + (B^n_\xi, \boldsymbol{w}_h)_s,\\
d_\tau e^n_{\eta,h}
&=e^n_{\xi,h} + B^n_\eta,
    \end{align}
\end{subequations}
where the interface error equations are imposed
\begin{subequations}
\label{error_robin}
\begin{align}
            A_{\Gamma,h} e^n_{u,h}+e^n_{F,h}=\frac{1}{2}A_{\Gamma,h}\left(e^{n-1}_{u,h}+e^{n-1}_{\xi,h}\right)+\frac{1}{2}\left(e^{n-1}_{F,h}+e^{n-1}_{S,h}\right)\\
            +\delta\left( A_{\Gamma,h} R_h\boldsymbol{u}^n + F(t_n) + \boldsymbol{\lambda}^n_h\right),\nonumber\\
        A_{\Gamma,h} e^n_{\xi,h}-e^n_{S,h}=\frac{1}{2}A_{\Gamma,h}\left(e^{n-1}_{u,h}+e^{n-1}_{\xi,h}\right)-\frac{1}{2}\left(e^{n-1}_{F,h}+e^{n-1}_{S,h}\right)\\
        +\delta\left( A_{\Gamma,h} R_h\boldsymbol{u}^n - F(t_n) - \boldsymbol{\lambda}^n_h\right).\nonumber
        \end{align}
\end{subequations}
\subsection{Auxiliary variables}
As in Section \ref{sec: t_aux}, we introduce two auxiliary variables, $\boldsymbol{\xi}^n_{a,h}$ and $\boldsymbol{\eta}^n_{a,h}$, for $0\le n\le N$ on the structural side. To this end, we first establish the following lemma, which provides bounds for $\|\partial_t^j\boldsymbol{\lambda}_h\|_{L^\infty(0,T;\Gamma,-,h)}$ and $\|\partial_t^j R_h\boldsymbol{u}\|_{L^\infty(0,T;\Gamma,+)}$, under $j=0,1,2$.
\begin{lemma}
\label{bound_lemma}
    The following estimates hold for $j=0, 1, 2$ and $0<h\le1$.
    \begin{align}
        \|\partial_t^j\boldsymbol{\lambda}_h\|_{L^\infty(0, T;\Gamma, -, h)}&\le Ch^{k}\le C, \label{lambda_bound}\\
        \|\partial_t^j R_h\boldsymbol{u}\|_{L^\infty(0, T; \Gamma, +)}&\le C.\label{R_hu_bound}
    \end{align}
\end{lemma}
\begin{proof}
    By definition \eqref{structure_proj}, linear lifting \eqref{lifting} and the approximation properties of the dynamic Ritz projection \eqref{dynamic_1},
    $$
    \begin{aligned}
\left|\left<\partial_t^j\lambda_h,\boldsymbol{\phi}_h\right>\right|&=|a_s(\partial_t^j(R_h\boldsymbol{\eta}-\boldsymbol{\eta},\mathcal{L}_s\boldsymbol{\phi})|
    \le\|\partial_t^j(R_h\boldsymbol{\eta}-\boldsymbol{\eta})\|_{H^1(\Omega_s)}\|\mathcal{L}_s\boldsymbol{\phi}_h\|_{H^1(\Omega_s)}\\
    &\le C\|\partial_t^j(R_h\boldsymbol{\eta}-\boldsymbol{\eta})\|_{H^1(\Omega_s)}\|\boldsymbol{\phi}_h\|_{H^{1/2}_{00}(\Gamma)}\le Ch^k\|\boldsymbol{\phi}_h\|_{\Gamma, +},
    \end{aligned}
    $$
    for $t\in[0, T]$. In terms of the second estimate, the inverse trace inequality and the linear interpolation error along with \eqref{dynamic_1} again yield
    \begin{equation}
    \begin{aligned}
        &\|\partial_t^j R_h\boldsymbol{u} - \partial_t^j\boldsymbol{u}\|_{H^1(\Gamma)} = \|\partial_t^j R_h\boldsymbol{u} - \mathcal{I}_h\partial_t^j\boldsymbol{u}+\mathcal{I}_h\partial_t^j\boldsymbol{u}-\partial_t^j\boldsymbol{u}\|_{H^1(\Gamma)}\\
        &\le Ch^{-1/2}\|\partial_t^j R_h\boldsymbol{u} - \mathcal{I}_h\partial_t^j\boldsymbol{u}\|_{H^1(\Omega_f)} + Ch^{k-1/2}\\
        &\le Ch^{-1/2}\|\partial_t^j R_h\boldsymbol{u} - \partial_t^j\boldsymbol{u}\|_{H^1(\Omega_f)} + Ch^{-1/2}\|\partial_t^j\boldsymbol{u} - \mathcal{I}_h\partial_t^j\boldsymbol{u}\|_{H^1(\Omega_f)} + Ch^{k-1/2}\\
        &\le Ch^{k-1/2},
    \end{aligned}
    \label{Ru-u}
    \end{equation}
    for $t\in [0, T]$. This implies $\|\partial_t^j R_h\boldsymbol{u}\|_{L^\infty(0, T; \Gamma, +)}\le C$ when $0<h\le1$.
\end{proof}
We now construct the auxiliary fields and establish the corresponding estimates.
\begin{lemma}
\label{lemma: hxi}
    For $0\le n\le N$, define the $\boldsymbol{\xi}_{a,h}^n\in V_{s, h}$ by
\begin{equation}
        (\nabla\boldsymbol{\xi}_{a, h}^n,\nabla\boldsymbol{w}_h)_s=0 \qquad
        \boldsymbol{\xi}_{a,h}^n = \boldsymbol{g}_{a, h}^n \text{ on } \Gamma,
        \label{xi_ah}
\end{equation}
where $\boldsymbol{g}_{a,h}^n\in \Lambda_h$ such that 
\begin{equation}
    (\boldsymbol{g}_{a,h}^n, \boldsymbol{\phi}_h)_{\Gamma, +}=-2\left<\delta( F(t_n)+\boldsymbol\lambda_h^n), \boldsymbol{\phi}_h\right>, \qquad\forall \boldsymbol{\phi}_h\in \Lambda_h.
    \label{weak_xiah}
\end{equation}
Then, the following estimate holds
\begin{equation}
    \Vert\boldsymbol{\xi}_{a,h}^n\Vert_{H^1(\Omega_s)}+\|\boldsymbol{\xi}^n_{a,h}\|_{\Gamma, +}\le C\tau.
\end{equation}
\end{lemma}
\begin{proof}
    From \eqref{lambda_bound} in Lemma \ref{bound_lemma}, $\|\delta(F(t_n)+\boldsymbol{\lambda_h^n})\|_{\Gamma, -, h}\le C\tau$. The rest of the proof follows the same lines as that of Lemma \ref{lemma:xi}.
\end{proof}
\begin{lemma}
\label{lemma:heta}
    For $0\le n\le N$, define the $\boldsymbol{\eta}_{a,h}^n\in V_{s,h}$ by
    \begin{equation}
    \begin{aligned}
        a_s(\boldsymbol{\eta}_{a,h}^n, \boldsymbol{w}_h)=2(\delta R_h\boldsymbol{u}^n, \boldsymbol{w}_h)_{\Gamma, +} \qquad\forall \boldsymbol{w}_h\in V_{s, h}.
        \end{aligned}
        \label{eta_ah}
\end{equation}
Then, the following estimate holds
\begin{equation}
    \Vert\boldsymbol{\eta}_{a,h}^n\Vert_{H^1(\Omega_s)}\le C\tau.
\end{equation}
\end{lemma}
\begin{proof}
From \eqref{Ru-u}, the inverse trace inequality, and the trace theorem,
$$
\begin{aligned}
    |(\partial_t^jR_h\boldsymbol{u}^n, \boldsymbol{w}_h)_{\Gamma, +}|&=|(\partial_t^jR_h\boldsymbol{u}^n - \partial^j_t\boldsymbol{u}(t_n), \boldsymbol{w}_h)_{\Gamma, +}+(\partial_t^j\boldsymbol{u}(t_n), \boldsymbol{w}_h)_{\Gamma, +}|\\
    &\le \|\partial_t^j(R_h\boldsymbol{u}^n-\boldsymbol u(t_n)\|_{\Gamma, +}\|\boldsymbol{w}_h\|_{\Gamma, +} + \left|\left<A_\Gamma\partial_t^j\boldsymbol{u}(t_n),\boldsymbol{w}_h\right>\right|\\
    &\le Ch^{k-1}\|\boldsymbol{w}_h\|_{H^1(\Omega_s)} + \|\partial_t^j\boldsymbol{u}(t_n)\|_{H^{3/2}(\Gamma)}\|\boldsymbol{w}_h\|_{H^1(\Omega_s)}\\
    &\le C\|\boldsymbol{w}_h\|_{H^1(\Omega_s)}
\end{aligned}
$$
for $j = 0, 1, 2$, $t\in[0, T]$, and $k\ge1$. Thus, 
$$|(\delta R_h\boldsymbol{u}^n, \boldsymbol{w}_h)_{\Gamma, +}|=\left|\int^{t_n}_{t_{n-1}}(\partial_tR_h\boldsymbol{u}^n, \boldsymbol{w}_h)_{\Gamma, +}\right|\le C\tau\|w_h\|_{H^1(\Omega_s)}.$$
The result then follows by combining the coercivity with above estimates.
\end{proof}
\begin{lemma}
\label{lemma: difh}
    For $1\le n\le N$, $d_\tau\boldsymbol{\xi}_{a,h}^n$ and $d_\tau\boldsymbol{\eta}_{a,h}^n$ satisfy
    \begin{equation}
        \Vert d_\tau\boldsymbol{\xi}_{a,h}^n\Vert_{H^1(\Omega_s)} + \Vert d_\tau\boldsymbol{\eta}_{a,h}^n\Vert_{H^1(\Omega_s)}\le C\tau.
    \end{equation}
\end{lemma}
\begin{proof}
    The proof follows the same line as that of Lemma \ref{lemma: dif}.
\end{proof}

Set
\begin{equation}
\begin{aligned}
    &\tilde{e}^n_{u,h} = e^n_{u,h}, \qquad \tilde{e}^n_{p,h}=e^n_{p,h}, \qquad \tilde{e}^n_{F,h}=e^n_{F,h},\\
    &\tilde{e}^n_{\xi,h} = e^n_{\xi,h} - \boldsymbol{\xi}_{a,h}^n, \quad \tilde{e}^n_{\eta,h}=e^n_{\eta,h} - \boldsymbol{\eta}_{a,h}^n, \quad \tilde{e}^n_{S,h}=e^n_{S,h} + 2A_{\Gamma,h}\delta R_h\boldsymbol{u}^n.
    \end{aligned}
    \label{tilde_h}
\end{equation}
The error equations \eqref{error_equation} are reformulated as
\begin{subequations}
\label{derror}
    \begin{align}
        &\rho_f(d_\tau \tilde{e}^n_{u,h},\boldsymbol{v}_h)_f
+a_f(\tilde{e}^n_{u,h},\boldsymbol{v}_h)
-(\tilde{e}^n_{p,h},\nabla\cdot\boldsymbol{v}_h)_f
=\left<\tilde{e}^n_{F,h},\boldsymbol{v}_h\right> + (B^n_u, \boldsymbol{v}_h)_f,
\\
&(\nabla\cdot \tilde{e}^n_{u,h},q_h)_f = 0,\\
&\rho_s(d_\tau \tilde{e}^n_{\xi,h},\boldsymbol{w}_h)_s
+a_s(\tilde{e}^n_{\eta,h},\boldsymbol{w}_h)
=-\left<\tilde{e}^n_{S,h},\boldsymbol{w}_h\right> + (B^n_\xi - \rho_sd_\tau\boldsymbol{\xi}^n_{a,h}, \boldsymbol{w}_h)_s,\\
&d_\tau \tilde{e}^n_{\eta,h}
=\tilde{e}^n_{\xi,h} + B^n_\eta + \boldsymbol{\xi}^n_{a, h}-d_\tau\boldsymbol{\eta}^n_{a, h},
    \end{align}
\end{subequations}
where the interface error equations are imposed
\begin{subequations}
\label{herror_tilde}
\begin{align}
            A_{\Gamma,h} \tilde{e}^n_{u,h}+\tilde{e}^n_{F,h}=\frac{1}{2}A_{\Gamma,h}\left(\tilde{e}^{n-1}_{u,h}+\tilde{e}^{n-1}_{\xi,h}\right)+\frac{1}{2}\left(\tilde{e}^{n-1}_{F,h}+\tilde{e}^{n-1}_{S,h}\right)\\
            +\delta^2\left( A_{\Gamma,h} R_h\boldsymbol{u}^n + F(t_n) + \boldsymbol{\lambda}^n_h\right),\nonumber\\
        A_{\Gamma,h} \tilde{e}^n_{\xi,h}-\tilde{e}^n_{S,h}=\frac{1}{2}A_{\Gamma,h}\left(\tilde{e}^{n-1}_{u,h}+\tilde{e}^{n-1}_{\xi,h}\right)-\frac{1}{2}\left(\tilde{e}^{n-1}_{F,h}+\tilde{e}^{n-1}_{S,h}\right)\\
        -\delta^2\left( A_{\Gamma,h} R_h\boldsymbol{u}^n - F(t_n) - \boldsymbol{\lambda}^n_h\right).\nonumber
        \end{align}
\end{subequations}
\subsection{Main results}
The bulk defect estimates for $B^n_u$, $B^n_\xi$ and $B^n_\eta$ are as follows
\begin{lemma}[Bulk error]
    For $1\le n\le N$, 
    \begin{align}
        \|B^n_u\|_f + \|B^n_\xi\|_s&\le C(h^{k+1} + \tau),\\
        \|B^n_\eta\|_E&\le C\tau.
    \end{align}
\end{lemma}
\begin{proof}
We only present the estimate for $\|B^n_u\|_f$. The remaining estimates follow by analogous arguments. From \eqref{dynamic_2} and Taylor's formula,
    \begin{align*}
        \|B^n_u\|_f&=\|\rho_f(d_\tau R_h\boldsymbol{u}^n-\partial_t\boldsymbol{u}(t_n))+(\boldsymbol{u}^n-R_h\boldsymbol{u}^n)\|_f\\
        &\le \rho_f\|d_\tau R_h\boldsymbol{u}^n-d_\tau\boldsymbol{u}(t_n)\|_f+\rho_f\|d_\tau\boldsymbol{u}(t_n) - \partial_t\boldsymbol{u}(t_n)\|_f + \|\boldsymbol{u}^n-R_h\boldsymbol{u}^n\|_f\\
        &\le C(h^{k+1} + \tau).
    \end{align*}
\end{proof}
We introduce the following discrete quantities:
\begin{equation*}
  \begin{aligned}
      \mathcal E_h^n&=\frac{\rho_s}{2}\Vert e_{\xi,h}^n\Vert^2_s+\frac{1}{2}\Vert e_{\eta,h}^n\Vert_E^2+\frac{\rho_f}{2}\Vert e_{u,h}^n\Vert^2_f,\\
      \mathcal D_h^n&=2\mu_f\tau\Vert\mathbb D(e_{u,h}^n)\Vert^2_f +\frac{\rho_s}{2}\Vert\delta e_{\xi,h}^n\Vert^2_s +\frac{1}{2}\Vert\delta e_{\eta,h}^n\Vert_E^2 + \frac{\rho_f}{2}\Vert\delta e_{u,h}^{n}\Vert^2_f,\\
      \mathcal I_h^n&=\frac{\tau}{2}\left(\Vert e_{u,h}^{n}\Vert_{\Gamma, +}^2 + \Vert e_{\xi,h}^{n}\Vert_{\Gamma, +}^2+\Vert e_{F,h}^n\Vert_{\Gamma,-,h}^2+\Vert e_{S,h}^n\Vert_{\Gamma, -,h}^2\right).
  \end{aligned}
\end{equation*}
For any error tuple use $\tilde{\mathcal{E}}^n_{h}, \tilde{\mathcal{D}}^n_{h}, \tilde{\mathcal{I}}^n_{h}$ for quantities above with the corresponding auxiliary errors introduced in \eqref{tilde_h}. We present our main approximation result based on an appropriate initialization such that
\begin{equation}
    \sqrt{\mathcal{E}^0_h+\mathcal{I}^0_h}\le C(h^{k+1}+\tau).
    \label{initialization}
\end{equation}
This initialization approximation property will be discussed in Section \ref{sec:initialization}.
\begin{theorem}[Main result]
    Suppose the initialization satisfies \eqref{initialization}. For fixed $L, \beta>0$, the numerical solution obtained by \eqref{discrete}-\eqref{discrete_robin} has the following error estimates:
    \begin{equation}
        \max_{0\le n\le N}\sqrt{\mathcal{E}^n_h+\mathcal{I}^n_h}\le C(h^{k+1}+\tau).
    \end{equation}
    Consequently,
    \begin{equation}
    \label{final_e}
        \max_{0\le n\le N}\left(\|\boldsymbol{u}(t_n)-\boldsymbol{u}^n_h\|_f + \|\boldsymbol{\xi}(t_n)-\boldsymbol{\xi}^n_h\|_s\right)\le C(h^{k+1}+\tau).
    \end{equation}
\end{theorem}
\begin{proof}
    By testing \eqref{derror} with $\tau(\tilde{e}_{u,h}, \tilde{e}_{p,h},\tilde{e}_{\xi,h})$, adding the equations together, integrating by parts and applying \eqref{polar}, one yields
    \begin{equation}
    \label{herror_1}
    \begin{aligned}
                \tilde{\mathcal{E}}^n_h&-\tilde{\mathcal{E}}^{n-1}_h+\tilde{\mathcal{D}}^n_h=\tau(B^n_u,\tilde{e}^n_{u,h})_f + \tau(B^n_\xi-\rho_sd_\tau\boldsymbol{\xi}^n_{a,h}, \tilde{e}^n_{\xi, h})_s\\&+\tau a_s(B^n_\eta+\boldsymbol{\xi}^n_{a, h}-d_\tau\boldsymbol{\eta}^n_{a, h}, \tilde{e}^n_{\eta,h})
                +\tau\left<\tilde{e}^n_{F,h}, \tilde{e}^n_{u,h}\right>-\tau\left<\tilde{e}^n_{S,h}, \tilde{e}^n_{\xi,h}\right>\\
                &\le\tau\sqrt{2\tilde{\mathcal{E}}_h^n}\underbrace{\left(\frac{\|B^n_u\|_f^2}{\rho_f}+\frac{\|B^n_\xi-\rho_sd_\tau\boldsymbol{\xi}^n_{a,h}\|^2_s}{\rho_s}+\|B_\eta^n+\boldsymbol{\xi}^n_{a, h}-d_\tau\boldsymbol{\eta}^n_{a, h}\|_E^2\right)^{1/2}}_{:=G^n_h}\\
                &+\tau\left<\tilde{e}^n_{F,h}, \tilde{e}^n_{u,h}\right>-\tau\left<\tilde{e}^n_{S,h}, \tilde{e}^n_{\xi,h}\right>.
    \end{aligned}
    \end{equation}
    The last inequality follows by the Cauchy inequality. By applying the isometry properties \eqref{iso} along with the error interface conditions \eqref{herror_tilde}, the last two terms on the right-hand side gives
    \begin{equation}
        \begin{aligned}
            \tau\left<\tilde{e}^n_{F,h}, \tilde{e}^n_{u,h}\right>-&\tau\left<\tilde{e}^n_{S,h}, \tilde{e}^n_{\xi,h}\right> = \frac{\tau}{4}\|\tilde{e}^{n-1}_{F, h}+\tilde{e}^{n-1}_{S, h}+2A_{\Gamma, h}\delta^2R_h\boldsymbol{u}(t_n)\|_{\Gamma,-,h}^2\\
            &+\frac{\tau}{4}\|A_{\Gamma,h}(\tilde{e}^{n-1}_{u, h}+\tilde{e}^{n-1}_{\xi, h})+2\delta^2(F(t_n)+\boldsymbol{\lambda^n_h})\|_{\Gamma,-,h}^2 - \tilde{\mathcal{I}}^n_h.
        \end{aligned}
    \end{equation}
    The triangle inequality in the product of two Hilbert spaces along with the isometry properties again imply that
    \begin{align}
    &\Biggl(
    \frac{\tau}{4}
    \|\tilde{e}^{n-1}_{F,h}+\tilde{e}^{n-1}_{S,h}
      +2A_{\Gamma,h}\delta^2R_h\boldsymbol{u}(t_n)
    \|_{\Gamma,-,h}^2
    \notag\\*
    &\qquad\qquad
    +\frac{\tau}{4}
    \|A_{\Gamma,h}
      (\tilde{e}^{n-1}_{u,h}+\tilde{e}^{n-1}_{\xi,h})
      +2\delta^2(F(t_n)+\boldsymbol{\lambda}_h^n)
    \|_{\Gamma,-,h}^2
    \Biggr)^{1/2}
    \notag\\
    &\le
    \left(
    \frac{\tau}{4}
    \|\tilde{e}^{n-1}_{u,h}+\tilde{e}^{n-1}_{\xi,h}
    \|_{\Gamma,+}^2
    +\frac{\tau}{4}
    \|\tilde{e}^{n-1}_{F,h}+\tilde{e}^{n-1}_{S,h}
    \|_{\Gamma,-,h}^2
    \right)^{1/2}
    \notag\\*
    &\qquad\qquad
    +\sqrt{\tau}
    \left(
    \|\delta^2(F(t_n)+\boldsymbol{\lambda}_h^n)
    \|_{\Gamma,-,h}^2
    +\|\delta^2R_h\boldsymbol{u}(t_n)\|_{\Gamma,+}^2
    \right)^{1/2}\le\sqrt{\tilde{\mathcal{I}}_h^{n-1}}
    \notag\\
    &
    +\sqrt{\tau}
    \left(
    \|\delta^2(F(t_n)+\boldsymbol{\lambda}_h^n)
    \|_{\Gamma,-,h}^2
    +\|\delta^2R_h\boldsymbol{u}(t_n)\|_{\Gamma,+}^2
    \right)^{1/2}
    =:\sqrt{\tilde{\mathcal{I}}_h^{n-1}}+b_h^n.
    \label{herror_2}
\end{align}
    Combining \eqref{herror_1}-\eqref{herror_2} gives
    $$
    \tilde{\mathcal{E}}^n_h+\tilde{\mathcal{I}}^n_h\le\left(\sqrt{\tilde{\mathcal{E}}^{n-1}_h+\tilde{\mathcal{I}}_h^{n-1}}+b^n_h\right)^2+\tau\sqrt{2}G^n_h\sqrt{\tilde{\mathcal{E}}^n_h+\tilde{\mathcal{I}}^n_h}.
    $$
    By using the elementary implication, $x^2\le a^2+bx\Rightarrow x\le a+b$ for $x, a, b\ge0$, again, and summing from 1 to $m$, we have
    \begin{equation}
        \sqrt{\tilde{\mathcal{E}}^m_h+\tilde{\mathcal{I}}^m_h}\le\sqrt{\tilde{\mathcal{E}}^0_h+\tilde{\mathcal{I}}^0_h}+\sum^m_{n=1}b^n_h+\tau\sqrt{2}\sum^m_{n=1}G^n_h.
    \end{equation}
    From Lemma \ref{lemma: hxi} - Lemma \ref{lemma: difh}, initialization \eqref{initialization} and the triangle inequality,
    $$
\sqrt{\tilde{\mathcal{E}}_{h}^0 + \tilde{\mathcal{I}}_{h}^0}\le C(\tau+h^{k+1}), \quad \sum^m_{n=1}b^n_h\le CT\tau^{3/2}, \quad \tau\sum^m_{n=1}G^n_h\le CT(\tau+h^{k+1}).$$
By applying Lemma \ref{lemma: hxi} and Lemma \ref{lemma:heta} again, the triangle inequality gives
\begin{equation}
    \sqrt{\mathcal{E}^m_h+\mathcal{I}^m_h}\le CT(\tau+h^{k+1}).
\end{equation}
Therefore, combining the dynamic Ritz projection approximations \eqref{dynamic_1} and \eqref{dynamic_2} yield \eqref{final_e}.
\end{proof}
\subsection{Initialization}
\label{sec:initialization}
In this section, we discuss the initialization. A trivial choice satisfying \eqref{initialization} is
\begin{equation}
    \boldsymbol{u}^0_h=R_h\boldsymbol{u}(0), \quad \boldsymbol{\eta}^0_h=R_h\boldsymbol{\eta}(0), \quad \boldsymbol{\xi}^0_h=\partial_t R_h\boldsymbol{\eta}(0), \quad F^0_h=S_h^0=F(0)|_{\Lambda_h}+\boldsymbol{\lambda}_h^0\in \Lambda_h',
\end{equation}
where $F(0)|_{\Lambda_h}$ is defined in the variational sense
$$\left<F(0)|_{\Lambda_h}, \boldsymbol{w}_h\right>=\left<F(0), \boldsymbol{w}_h\right> \qquad\forall\boldsymbol{w}_h\in\Lambda_h.$$
In this case, $\mathcal{E}^0_h + \mathcal{I}^0_h$ vanishes and therefore \eqref{initialization} holds. However, extra projection equations and computations for $R_h\boldsymbol{u}^0$, $R_h\boldsymbol{\xi}^0_h$ and the interface load $\boldsymbol{\lambda}^0_h$ are needed. When $k\ge2$, a more convenient choice is
\begin{equation}
\label{k2}
    \boldsymbol{u}^0_h=\mathcal{I}_h\boldsymbol{u}(0), \quad \boldsymbol{\eta}^0_h=R_h\boldsymbol{\eta}(0), \quad \boldsymbol{\xi}^0_h=\mathcal{I}_h\boldsymbol{\xi}(0), \quad F^0_h=S_h^0=F(0)|_{\Lambda_h}\in \Lambda_h'.
\end{equation}

\begin{lemma}
    When $k\ge2$ and $0<h\le 1$, the estimate \eqref{initialization} holds for the initialization given in \eqref{k2}.
\end{lemma}
\begin{proof}
    From the definition, $e^0_{\eta, h}=0$, $e^0_{F,h}=e^0_{S,h}=\boldsymbol{\lambda}^0_h$. By \eqref{lambda_bound},
    \begin{equation}
        \frac{\tau}{2}(\|e^0_{F,h}\|^2_{\Gamma, -, h}+\|e^0_{S,h}\|^2_{\Gamma, -, h})=\tau\|\boldsymbol{\lambda}^0_h\|^2_{\Gamma, -, h}\le C\tau h^{2k}.
    \end{equation}
    For the velocity error on the interface, the inverse trace inequality, and the dynamic Ritz projection error along with the standard interpolation error estimates yield
    \begin{equation}
        \frac{\tau}{2}(\|e^0_{u, h}\|^2_{\Gamma, +}+\|e^0_{\xi,h}\|^2_{\Gamma, +})\le C\tau h^{2k-1}.
    \end{equation}
    Combining the bulk term, we have
    \begin{equation}
        \sqrt{\mathcal{E}^0_h+\mathcal{I}^0_h}\le C (h^{k+1}+\sqrt{\tau}h^k+\sqrt{\tau}h^{k-1/2}).
    \end{equation}
    By using the Young's inequality,
    $$
    \sqrt{\tau}h^{k-1/2}\le\frac{1}{2}(\tau+h^{2k-1}), \qquad \sqrt{\tau}h^{k}\le\frac{1}{2}(\tau+h^{2k}).
    $$
    When $k\ge 2$ and $0<h\le1$, $h^{2k}\le h^{2k-1}\le h^{k+1}$.
\end{proof}
\section{Numerical experiments}
\label{numerical}
In this section, we assess the accuracy of the proposed decoupled scheme using a manufactured solution. Section~\ref{sec:discussion} identifies a sufficient condition for first-order temporal convergence when $\beta=0$. We use a manufactured solution to compare periodic and Dirichlet boundary conditions. 
\begin{figure}[htbp]
    \centering
    \begin{tikzpicture}[
        x=3.6cm, y=1.5cm,
        >=Stealth,
        interface/.style={red!75!black, very thick},
        extension/.style={densely dashed, thick},
        every node/.style={font=\small}
    ]
        \draw[thick] (0,1) -- (1,1);
        \draw[thick] (0,-1) -- (1,-1);

        \draw[densely dashed] (0,-1) -- (0,1);
        \draw[densely dashed] (1,-1) -- (1,1);

        \draw[interface]
            plot[domain=0:1, samples=100]
                (\x,{0.5 + 0.2*sin(360*\x)});
        \draw[interface]
            plot[domain=0:1, samples=100]
                (\x,{-0.5 + 0.2*sin(360*\x)});

        \foreach \y in {-1,1} {
            \draw[extension] (-0.3,\y) -- (0,\y);
            \draw[extension] (1,\y) -- (1.3,\y);
        }
        \foreach \c in {-0.5,0.5} {
            \draw[extension, red!75!black]
                plot[domain=-0.3:0, samples=35]
                    (\x,{\c + 0.2*sin(360*\x)});
            \draw[extension, red!75!black]
                plot[domain=1:1.3, samples=35]
                    (\x,{\c + 0.2*sin(360*\x)});
        }

        \node at (0.50, 0.82) {$\Omega_s$};
        \node at (0.50, 0.00) {$\Omega_f$};
        \node at (0.50,-0.82) {$\Omega_s$};
        \node[red!75!black] at (1.12, 0.15) {$y=0.5 + 0.2\sin(2\pi x)$};
        \node[red!75!black, above left] at (0.25,0.7) {$\Gamma_t$};
        \node[red!75!black, below right] at (0.75,-0.7) {$\Gamma_b$};
        \node[red!75!black] at (-0.08, -0.18) {$y=-0.5 + 0.2\sin(2\pi x)$};
        \node at (1.2, -0.9) {$y = -1$};
        \node at (1.2, 1.12) {$y = 1$};
        \node[below] at (0,-1.04) {$x=0$};
        \node[below] at (1,-1.04) {$x=1$};
        \node[above] at (0.5,1.02) {Clamped boundary};
        \node[below] at (0.5,-1.12) {Clamped boundary};
    \end{tikzpicture}
    \caption{Configuration with sinusoidal interfaces and clamped upper and lower boundaries. The lateral boundaries at \(x=0\) and \(x=1\) are subject to either periodic or Dirichlet boundary conditions.}
    \label{fig:periodic-geometry}
\end{figure}
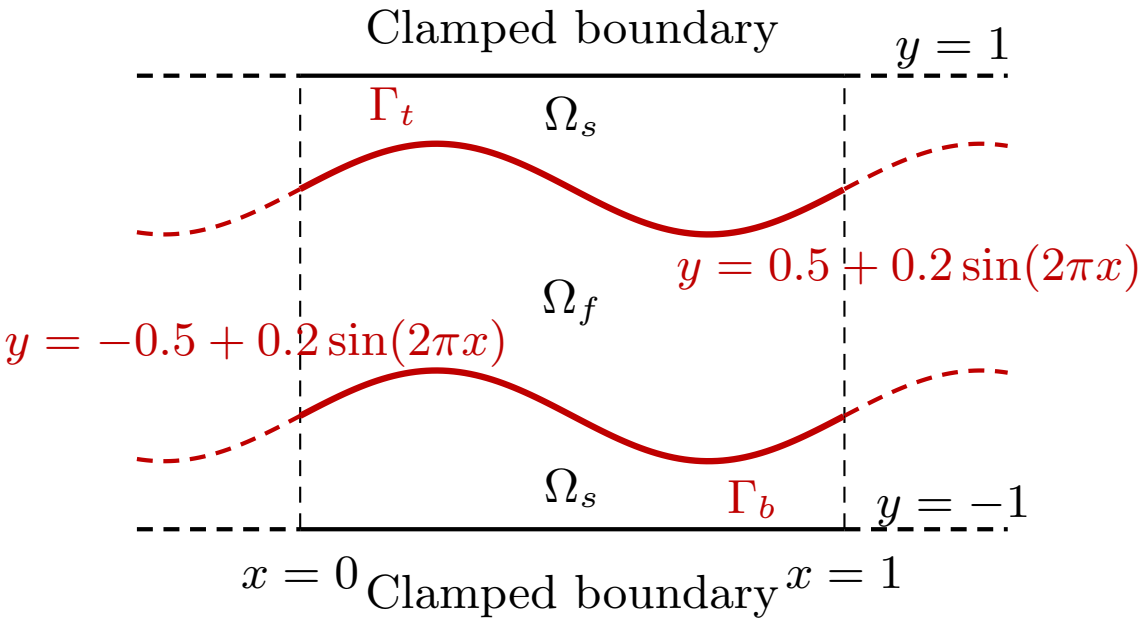

We consider the fluid–structure configuration illustrated in Fig.~\ref{fig:periodic-geometry}. The fluid domain is enclosed by two solid regions, separated by two sinusoidal interfaces $\Gamma_t$ and $\Gamma_b$, with clamped boundary conditions imposed at $y=\pm 1$. As indicated by the dashed extensions, the configuration can be either (i) periodically extended in the horizontal direction, or (ii) truncated by imposing Dirichlet boundary conditions at $x=0$ and $x=1$. These two settings allow us to investigate the influence of boundary compatibility on the temporal convergence of existing loosely coupled schemes and to examine whether the proposed scheme can recover optimal convergence. The model parameters are chosen as $\rho_f=\rho_s=\mu_f=\mu_s=\lambda_s=1.0$. We take the same exact solution for both configurations. Let $B(y)=(1-y^2)^2$, $
P(x)=\bigl(1-\cos(kx)\bigr)
\exp\!\left(-\sin^2(kx/2)/w^2\right)$,
where $k=2\pi$, $w=0.25$. The manufactured solution is
\begin{align*}
&\boldsymbol{u}=\boldsymbol{\eta} = \boldsymbol{\xi}
=e^t
\begin{pmatrix}
P(x)B'(y)\\
-P'(x)B(y)
\end{pmatrix}, \qquad p(x, y, t)=0.
\end{align*}
The simulation is carried out until the final time $T=1.0$. The time step sizes $\tau$ are set as $1.0/n$, where $n=8, 16, 32, 64, 128, 256$, while the mesh size is fixed, namely, $h=0.002$. For spatial discretizations, the $P^2-P^1-P^2$ element is used for $(\boldsymbol{u}, p, \boldsymbol{\eta})$. All the computations are in NGSolve \cite{schoberl1997netgen, schoberl2014c++}. We introduce the following error norms
$$
E(\boldsymbol{u})=\max_n\|\boldsymbol{u}(t_n)-\boldsymbol{u}^n_h\|_f, ~ E(\boldsymbol{\xi})=\max_n\|\boldsymbol{\xi}(t_n)-\boldsymbol{\xi}^n_h\|_s, ~E(\boldsymbol{\eta})=\max_n\|\boldsymbol{\eta}(t_n)-\boldsymbol{\eta}^n_h\|_E.
$$

To avoid introducing a second independent tuning parameter, we set $\beta=1/(2L)$ in the proposed scheme. This choice is motivated by the Taylor-based Schwarz transmission condition for the scalar model in~\cite[Section 4.1]{gander2006optimized}, where the coefficient of the second-order term is determined by the zeroth-order coefficient through the same relation. With $L=10$, this gives $\beta=0.05$. 

The temporal errors are presented in Figure \ref{temporal_rate}, showing that the proposed scheme consistently yields the smallest errors across all variables. For Dirichlet conditions, the proposed scheme with $\beta=0$ exhibits suboptimal (nearly optimal) convergence for $E(\boldsymbol{u})$ and $E(\boldsymbol{\eta})$, as shown in Fig \ref{temporal_rate}(b) and (f). In contrast, introducing a positive $\beta$ restores optimal temporal convergence. The existing loosely coupled scheme exhibits a similar convergence behavior to the $\beta=0$ case for $E(\boldsymbol{\eta})$; see Fig \ref{temporal_rate}(f). For periodic interfaces, optimal convergence is approached even with $\beta=0$. These observations are consistent with the discussion in Section \ref{sec:discussion}.

\begin{figure}[t]
    \centering

    \begin{overpic}[width=0.8\linewidth]{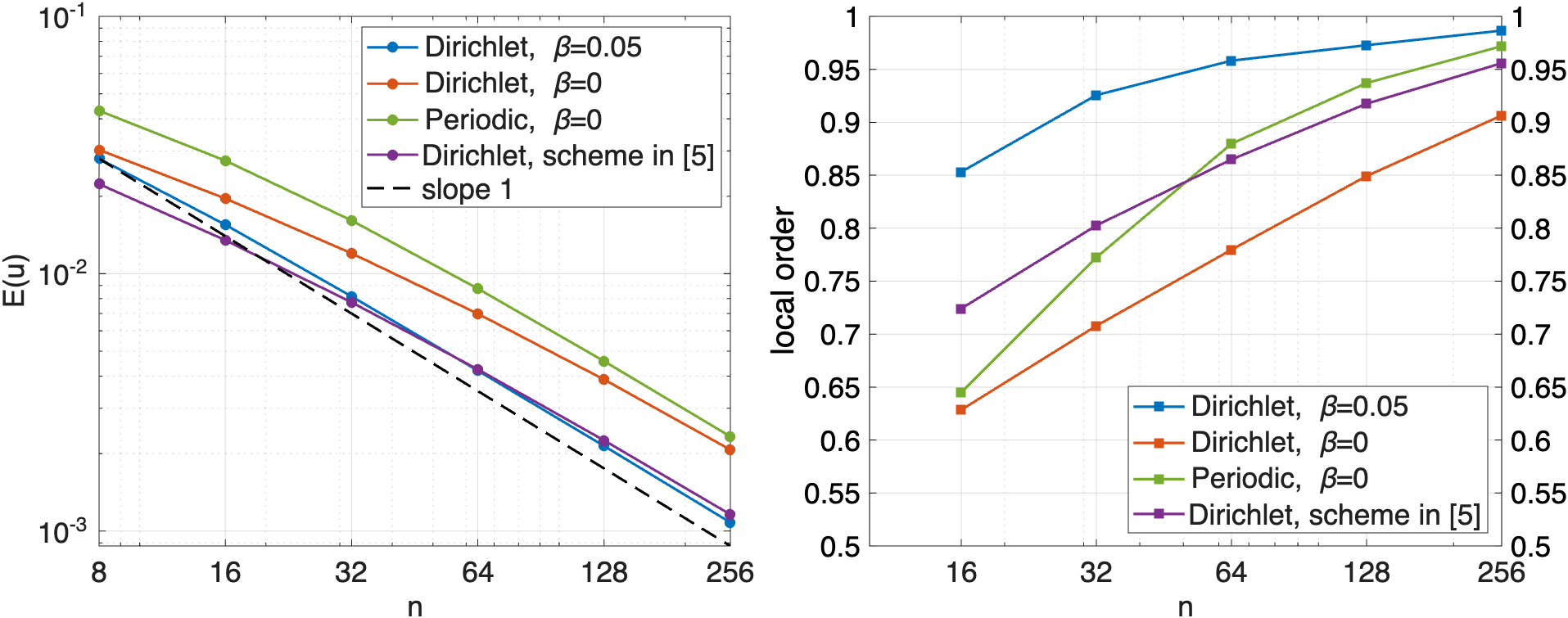}
        \put(0, 34){\textbf{(a)}}
        \put(57, 34){\textbf{(b)}}
    \end{overpic}

    \vspace{0.3cm}

    \begin{overpic}[width=0.8\linewidth]{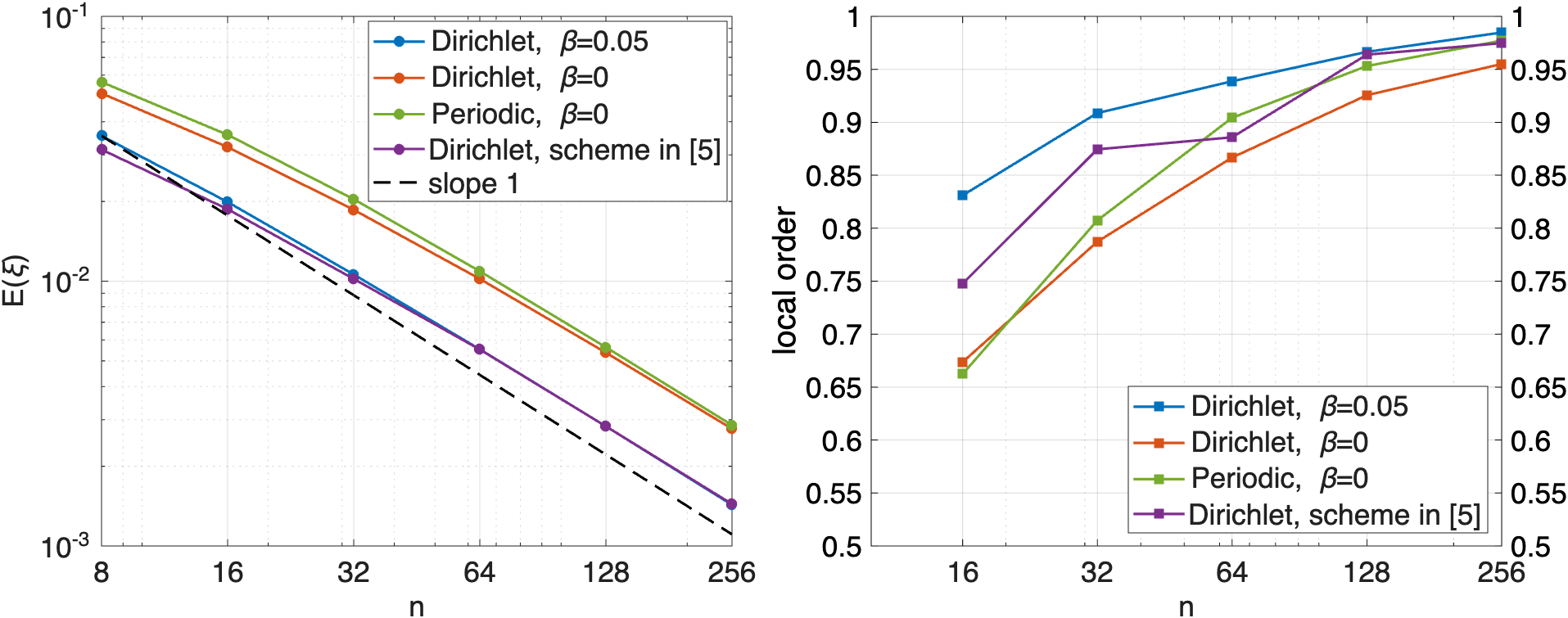}
        \put(0, 34){\textbf{(c)}}
        \put(57, 34){\textbf{(d)}}
    \end{overpic}

    \vspace{0.3cm}

    \begin{overpic}[width=0.8\linewidth]{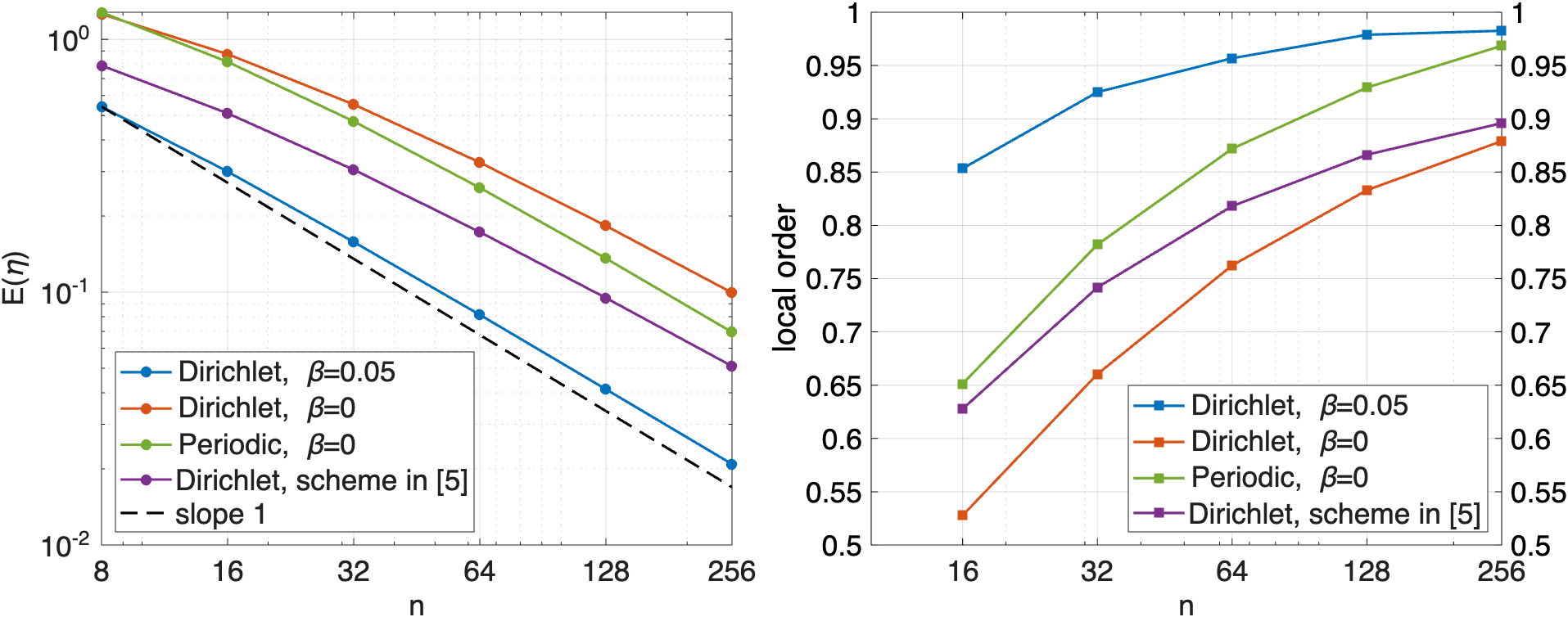}
        \put(0, 32){\textbf{(e)}}
        \put(57, 32){\textbf{(f)}}
    \end{overpic}

    \caption{Error (left) and local convergence order (right)
    trajectories of $E(\boldsymbol{u})$ (top),
    $E(\boldsymbol{\xi})$ (middle), and
    $E(\boldsymbol{\eta})$ (bottom) for different boundary
    conditions and coupling schemes with $L=10$.}
    \label{temporal_rate}
\end{figure}

\begin{figure}
    \centering
    \includegraphics[width=0.4\linewidth]{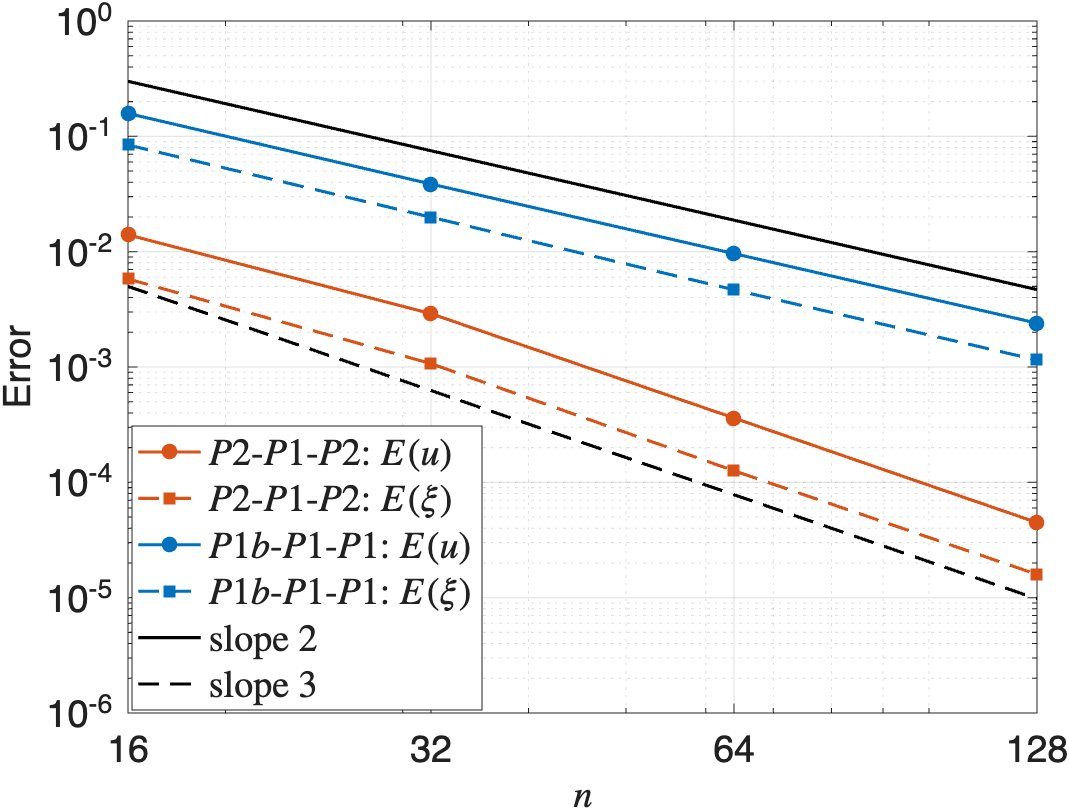}
    \caption{Errors for the P2-P1-P2 element and the P1b-P1-P1 element under initialization \eqref{k2}.}
    \label{spatial_rate}
\end{figure}

The $L^2$ spatial convergence results are presented in Figure \ref{spatial_rate}. The simulation is carried out until the final time $T=0.25$, using a sufficiently small time step size $\tau=2.5\times10^{-5}$ to ensure that the errors from time discretizations are negligible. The mesh sizes $h$ are set as $1.0/n$, where $n=16, 32, 64, 128$. We apply the initialization \eqref{k2} for these two cases. Both elements exhibit the optimal spatial convergence rates in the $L^\infty(0, T; L^2)$ norm for the fluid velocity $\boldsymbol{u}$ and the structure velocity $\boldsymbol{\xi}$. Under the simplified initialization \eqref{k2}, the third-order convergence of the P2-P1-P2 element agrees with the theoretical result established for $k\ge2$ in Section~\ref{sec:initialization}. The P1b-P1-P1 element also achieves its optimal second-order convergence rate with the same initialization, although the case $k=1$ is not covered by that result. Thus, the experiments demonstrate that the simplified initialization also performs optimally for the lower-order element in this test.
\section{Conclusion}
In this work, we have developed a concurrent scheme for thick FSI that closes the triangle of loose coupling, unconditional stability, and optimal temporal convergence. Moreover, we establish optimal-order error estimates in the $L^\infty(0,T;L^2)$ norm by employing the dynamic Ritz projection. Our analysis also provides insights into the conditions under which existing loosely coupled schemes may recover optimal convergence rates. For $\beta>0$, the Laplace-Beltrami operator provides the control required for the auxiliary harmonic lifting. For $\beta=0$, optimal temporal convergence can be recovered under additional endpoint compatibility conditions on the interface stress. Numerical experiments with Dirichlet and periodic boundary conditions support these conclusions and demonstrate optimal spatial $L^2$ convergence for both the P2-P1-P2 and P1b-P1-P1 elements.

The present analysis concerns a linear FSI model on fixed domains and assumes sufficient solution regularity. Extending the error estimates to solutions with reduced regularity and to nonlinear problems on moving domains constitutes a natural direction for future research. Since the current justification of this initialization requires $k\ge2$, the optimal convergence observed for the P1b-P1-P1 element under the simplified initialization \eqref{k2} also motivates a sharper analysis. A further question is whether an analysis of the interface operators, inspired by optimized Schwarz methods~\cite{gander2006optimized}, can guide the choice of $L$ and $\beta$ to minimize the splitting error.

\section*{Declaration of AI use}
During the preparation of this work, GPT-6 Astra and GPT-6.1 Sol were used to explore proof strategies and manufacture analytical solutions. The authors reviewed and revised the AI-assisted material and independently verified all mathematical statements and proofs. The authors assume full responsibility for the results and the final manuscript.

\bibliographystyle{siamplain}
\bibliography{references}
\end{document}